\documentclass{compositio}
\usepackage{mathrsfs}
\usepackage{amsmath}
\usepackage{amssymb}
\usepackage{verbatim}
\usepackage{xcolor}
\usepackage{graphicx}
\usepackage{textcomp}
\usepackage[all]{xy}
\numberwithin{equation}{section}

\theoremstyle{plain}
\newtheorem{theorem}{Theorem}[section]

\newtheorem{proposition}{Proposition}[section]
\newtheorem{corollary}{Corollary}[section]
\newtheorem{lemma}{Lemma}[section]

\theoremstyle{definition}
\newtheorem{definition}{Definition}[section]

\theoremstyle{remark}

\begin{document}

\title{On Twisted Constants of the Form-Type Calabi-Yau Equation I}

\author{Hongjie Wang}
\email{wanghongjie@fudan.edu.cn}

\begin{abstract}
    We discuss the range of twisted constants of the form-type Calabi-Yau equation on a compact K\"ahler manifold of complex dimension at least $3$ in this paper. The solution space of the same equation is also discussed.
\end{abstract}

\maketitle

\section{Introduction}\label{sec-intro}

Assume that $X$ is a connected compact K\"ahler manifold such that 
\[
n=\dim_{\mathbb{C}}\,X\geqslant 3.
\]
Fix a smooth $d$-closed strictly positive $(n-1,n-1)$-form $\Theta_{org}$ and a smooth volume form $\mu$ with 
\[
\int_{X}{\mu}=1.
\] 
Following the convention of Fu and Xiao in \cite{FX14}, the Bott-Chern class 
\[
\xi=[\Theta_{org}]_{\text{BC}}\in H^{n-1,n-1}_{\text{BC}}(X,\mathbb{R})
\]
is called a balanced class. According to the paper \cite{Mic82} of Michelsohn, every strictly positive $(n-1,n-1)$-form $\Theta$ has a unique strictly positive root, which we denote by $\omega_{\Theta}$, such that 
\[
\omega^{n-1}_{\Theta}=\Theta.
\]
For convenience, we denote 
\[
\begin{aligned}
	\mathcal{P}(\xi)&=\{\Theta_{org}+\sqrt{-1}\partial\overline{\partial}\varphi>0\mid \varphi\in C^{\infty}(X,\Lambda^{n-2,n-2}_{\mathbb{R}})\},\\
	\mathcal{S}(\xi,\mu)&=\{\Theta\in \mathcal{P}(\xi)\mid \omega^{n}_{\Theta}=C(\Theta)\mu\text{ for a positive constant $C(\Theta)>0$}\}.
\end{aligned}
\] 
Here $C^{\infty}(X,\Lambda^{k,k}_{\mathbb{R}})$ is the space of all the real smooth $(k,k)$-forms on $X$. And it is clear that    
\[
C(\Theta)=\int_{X}{\omega^{n}_{\Theta}}
\]
due to our assumption on $\mu$. And we denote
\[
\begin{aligned}
	m(\xi,\mu)&=\inf_{\Theta\in \mathcal{S}(\xi,\mu)}{C(\Theta)},\\ M(\xi,\mu)&=\sup_{\Theta\in \mathcal{S}(\xi,\mu)}{C(\Theta)}.
\end{aligned}
\]
\begin{theorem}\label{thm-inf-zero}
	Under the assumptions above, we have 
	\[
	m(\xi,\mu)=0.
	\]
	And it cannot be attained by any $\Theta\in\mathcal{S}(\xi,\mu)$.
\end{theorem}

For every $[\Theta]_{\text{BC}}\in\overline{\mathcal{B}}(X)$, we define 
\[
\widehat{vol}([\Theta]_{BC})=\inf_{a\in \text{Big}(X)}{\big(\frac{[\Theta]_{\text{BC}}\cdot a}{vol(a)^{\frac{1}{n}}}\big)^{\frac{n}{n-1}}}
\]
in view of duality in the sense of Xiao in \cite{Xiao17}. Here the dual pair is
\begin{equation}\label{eq-BDPPFX-dual}
	\mathcal{B}(X)^{\vee}=\mathcal{E}^{1,1}(X)=\iota(	\mathcal{E}^{1,1}_{\partial\overline{\partial}}(X)),
\end{equation}
where 
\[
\begin{aligned}
	\mathcal{B}(X)&=\{[\Theta]_{\text{BC}}\in H^{n-1,n-1}_{\text{BC}}(X,\mathbb{R})\mid \omega_{\Theta}\text{ is a balanced metric on $X$}\},\\
	\mathcal{E}^{1,1}(X)&=\{[T]_{\text{BC}}\in H^{1,1}_{\text{BC}}(X,\mathbb{R})\mid \text{$T$ is a $d$-closed positive current on $X$}\},\\
	\mathcal{E}^{1,1}_{\partial\overline{\partial}}(X)&=\{[T]_{\text{A}}\in V^{1,1}(X,\mathbb{R})\mid \text{$T$ is a $\partial\overline{\partial}$-closed positive current on $X$}\}
\end{aligned}
\]
are the balanced cone, the pseudo-effective $(1,1)$-class cone and the pseudo-effective Aeppli $(1,1)$-class cone of $X$, respectively and $Big(X)=\mathcal{E}^{1,1}(X)^{\circ}$. And 
\[
\iota:V^{1,1}(X,\mathbb{R})\longrightarrow H^{1,1}_{\text{BC}}(X,\mathbb{R})
\]
is the canonical isomorphism induced by the $\partial\overline{\partial}$-lemma on $X$. The interesting duality (\ref{eq-BDPPFX-dual}) is a corollary of the works of Boucksom, Demailly, P\u{a}un, Peternell, Toma, Fu, Xiao, as well as that of Tosatti in \cite{BDPP13,Toma10,FX14,Tos26} which is equivalent to the transcendental Morse inequality on a compact K\"ahler manifold. For a compact K\"ahler $X$, this volume function is less than the polar volume function in view of the duality 
\[
\begin{aligned}
	\mathcal{K}(X)^{\vee}&=\mathcal{E}^{n-1,n-1}(X)\\
	:&=\{[\Gamma]_{\text{BC}}\in H^{n-1,n-1}_{\text{BC}}(X,\mathbb{R})\mid \text{$d\Gamma=0$ and $\Gamma\geqslant 0\in D'^{n-1,n-1}(X)$}\}.
\end{aligned}
\]
outside $\overline{\mathbf{b}(\mathcal{K}(X))}$. Here $D'^{n-1,n-1}(X)$ is the space of real currents of bidegree $(n-1,n-1)$ on $X$.

\begin{theorem}\label{thm-sup-vol}
	Under the setting above, we have 
	\[
	M(\xi,\mu)=\widehat{vol}(\xi)\in (0,+\infty).
	\]
	In particular, it is independent of the normalized volume form $\mu$.
\end{theorem}

The proof of the Theorem \ref{thm-sup-vol} immediately implies the following corollary, which recovers the equivalence of analytic volume and cohomological volume in the case of big $(1,1)$-class. We remark that by the results of Alessandrini and Bassanelli in \cite{AB93}, every compact complex manifold in the Fujiki class $\mathcal{C}$ admits a balanced metric. 

\begin{corollary}\label{cor-intro-vol-equivalence-Fujiki}
	If $X$ is a compact complex manifold in the Fujiki class $\mathcal{C}$, such that 
	\[
	n=\dim_{\mathbb{C}}X\geqslant 3.
	\]
	Then for every $\xi\in\mathcal{B}(X)$, 
	\begin{equation}\label{eq-equivalent-vol-Fujiki-class}
		\sup_{\Theta\in\mathcal{P}(\xi)}{\int_{X}{\omega^{n}_{\Theta}}}=\inf_{\beta\in Big^{1,1}(X)}{\big(\frac{\xi\cdot\beta}{vol(\beta)^{\frac{1}{n}}}\big)^{\frac{n}{n-1}}}=\widehat{vol}(\xi).
	\end{equation}
	The identity (\ref{eq-equivalent-vol-Fujiki-class}) generalizes the equivalence of the analytic volume and the cohomological volume of every big $(1,1)$-class on an arbitrary algebraic manifold to the case of every balanced class on an arbitrary Fujiki manifold of dimension at least $3$.
\end{corollary}

The proof of Corollary \ref{cor-intro-vol-equivalence-Fujiki} also gives a partial answer to a conjecture posed by Popovici in their paper \cite[Conjecture 6.1]{Popv17}.

\begin{corollary}\label{cor-intro-FX-duality-to-Fujiki}
	If $X$ is a compact complex manifold in the Fujiki class $\mathcal{C}$ such that 
	\[
	n=\dim_{\mathbb{C}}X\geqslant 3.
	\]
	Then 
	\[
	\mathcal{B}(X)^{\vee}=\iota(\mathcal{E}^{1,1}_{\partial\overline{\partial}}(X)).
	\]
\end{corollary} 

Moreover, we also obtain the necessary and sufficient condition of the attainability of $M(\xi,\mu)$.

\begin{theorem}\label{thm-attain-time}
	Under the assumptions above, if $\Theta\in \mathcal{S}(\xi,\mu)$ extremizes $C(\Theta)$, then $\omega_{\Theta}$ is a Calabi-Yau metric. 
\end{theorem}

We remark that the fact that the supremum of the twisted constant is attainable when $\xi\in\mathbf{b}(\mathcal{K}(X))$ is a result already obtained by Fu, Wang and Wu in \cite{FWW10}. The proof of the rest part of Theorem \ref{thm-attain-time} is contained in the second part of our series.

The final theorem of this paper is a description of the solution space $\mathcal{S}(\xi,\mu)$ in our setting.
\begin{theorem}\label{thm-S-contractible}
	The solution space $\mathcal{S}(\xi,\mu)$ is a strong deformation retract of the convex space $\mathcal{P}(\xi)$ with respect to the topology of smooth forms( in the sense of current theory). Therefore, $\mathcal{S}(\xi,\mu)$ is contractible. The set
	\[
	\{C(\Theta)\mid \Theta\in \mathcal{S}(\xi,\mu)\}=
	\left\{
	\begin{aligned}
		&(0,\widehat{vol}(\xi)],\quad [\Theta]_{\text{BC}}\in\mathbf{b}(\mathcal{K}(X)),\\
		&(0,\widehat{vol}(\xi)),\quad \text{otherwise.}
	\end{aligned}
	\right.
	\]
\end{theorem}

We are going to extend and strengthen the description of the solution space in a broader sense in the second part of the series.

The organization of this paper is as following. We give the necessary tools and theorems to discuss our results in Section \ref{sec-pre}. In Section \ref{sec-collapse}, we show that the infimum of twisted constants is $0$ and Theorem \ref{thm-S-contractible}. In Section \ref{sec-sup}, the supremum of twisted constants is obtained in our setting. Finally, we make several observations, from which we deduce some corollaries in Section \ref{sec-corollaries}.

\section{Preliminaries}\label{sec-pre}
The following theorems are indispensable for later discussions. 
\begin{theorem}[Tosatti-Weinkove\cite{TW17}]\label{thm-TosWein}
	Assume that $(X,\omega)$ is a compact K\"ahler manifold, such that 
	\[
	n=\dim_{\mathbb{C}}X\geqslant 3.
	\] 
	Let $\Theta_{0}$ be a smooth $d$-closed positive $(n-1,n-1)$-form, and $\mu$ be a smooth volume form on $X$. Then there exists a unique constant $b$ and a smooth function $u$( unique up to a real constant), such that 
	\[
	\left\{
	\begin{aligned}
		&\Theta_{u}=\Theta_{0}+\sqrt{-1}\partial\overline{\partial}u\wedge\omega^{n-2},\\
		&\omega^{n}_{\Theta_{u}}=e^b\mu.
	\end{aligned}
	\right.
	\]
\end{theorem}

\begin{theorem}[{Fu-Xiao\cite{FX14}[Lemma 3.3, Remark 3.4]}]\label{thm-FX-dual}
	Let $(X,\omega)$ be a compact K\"ahler manifold such that 
	\[
	n=\dim_{\mathbb{C}}X\geqslant 2.
	\]
	Denote by $\mathcal{E}^{1,1}_{\partial\overline{\partial}}(X)\subseteq V^{1,1}(X,\mathbb{R})$( here $V^{1,1}(X,\mathbb{R})$ is the real $(1,1)$-Aeppli cohomology group of $X$) the convex cone generated by $\partial\overline{\partial}$-closed positive $(1,1)$-currents. Then 
	\[
	(\iota(\mathcal{E}^{1,1}_{\partial\overline{\partial}}(X)))^{\vee}=\overline{\mathcal{B}(X)}.
	\] 
\end{theorem}

\begin{theorem}[Tosatti\cite{Tos26}]\label{thm-Morse-ineq}
	Assume $(X,\omega)$ is a compact K\"ahler manifold, such that 
	\[
	n=\dim_{\mathbb{C}}X\geqslant 2.
	\] 
	For nef real classes $A$, $B$ on $X$. Then we have 
	\[
	vol(A-B)\geqslant A^{n}-nA^{n-1}\cdot B.
	\]
	And this is equivalent to the following duality of the convex cones
	\[
	\mathcal{B}(X)^{\vee}=\mathcal{E}^{1,1}(X)
	\]
	by the remarks in the paper \cite{FX14} of Fu and Xiao. 
\end{theorem}

\begin{theorem}[Boucksom\cite{Bouc02}]\label{thm-transcendental-Fujita-aprxmt-of-divisor-volume}
	Let $X$ be a compact K\"ahler manifold, and let $[T]_{\text{BC}}\in Big(X)$. Then for every $\varepsilon>0$, there exists a modification $\pi:\widetilde{X}\rightarrow X$, a K\"ahler class $[\omega]_{\text{BC}}$ and an effective real divisor $D$ on $\widetilde{X}$ such that 
	\begin{itemize}
		\item [(1)]  $\pi^{\ast}[T]_{\text{BC}}=[\omega]_{\text{BC}}+[D]$ as cohomology classes,
		\item [(2)] $|vol([T]_{\text{BC}})-vol([\omega]_{\text{BC}})|<\varepsilon$.
	\end{itemize}
\end{theorem}

\section{Proof of Theorem \ref{thm-inf-zero} and Theorem \ref{thm-S-contractible}}\label{sec-collapse}

We fix an auxiliary K\"ahler form $\alpha$ on the compact K\"ahler manifold $X$ in the beginning. By Theorem \ref{thm-TosWein}, we can directly obtain the following result. And we assume that $\mu$ is always normalized in this section.

\begin{proposition}\label{prop-welldefined-correction}
	Under the assumptions above, for every smooth positive $(n-1,n-1)$-form $\Theta_{0}$, there is a unique smooth real function $u$, normalized by 
	\[
	\int_{X}{u\mu}=0,
	\]
	and a unique positive constant $C$, such that 
	\begin{equation}\label{eq-make-correction-clear}
		\left\{
		\begin{aligned}
			&\Theta_{u}=\Theta_{0}+\sqrt{-1}\partial\overline{\partial}u\wedge \alpha^{n-2},\\
			&\omega^{n}_{\Theta_{u}}=C\mu.
		\end{aligned}
		\right.
	\end{equation}
\end{proposition}

Now we can define the correction operator from Proposition \ref{prop-welldefined-correction}.

\begin{definition}\label{def-correction-operator}
	Following the assumptions in Proposition \ref{prop-welldefined-correction}, we denote by
	\[
	\begin{aligned}
		R_{\alpha}:\mathcal{P}(\xi)&\longrightarrow \mathcal{S}(\xi,\mu)\\
		\Theta_{0}&\mapsto \Theta_{u}
	\end{aligned}
	\]
	the correction operator with respect to the K\"ahler form $\alpha$. Moreover, we denote by
	\[
	\begin{aligned}
		C_{\alpha}:\mathcal{P}(\xi)&\longrightarrow \mathbb{R}_{+}\\
		\Theta_{0}&\mapsto C(R_{\alpha}(\Theta_{0}))
	\end{aligned}
	\]
	the correction functional with respect to the K\"ahler form $\alpha$.
\end{definition}

Now we notice the continuity of the operator $R_{\alpha}$. 

\begin{lemma}\label{lem-correction-oprt-contin}
	The operator $R_{\alpha}$ is continuous in the topology of smooth forms( in the sense of current theory). Its normalized function $u$ and the correction functional $C_{\alpha}$ depend continuously on $\Theta_{0}\in \mathcal{P}(\xi)\subset C^{\infty}(X,\Lambda^{n-1,n-1}_{\mathbb{R}})$.
\end{lemma}

\begin{proof}
	Fix a positive integer $k\geqslant n+4$( this $n+4$ is sufficient for our application by Fu-Wang-Wu\cite{FWW10} which is necessary for raising the regularity of a weak solution) and fix an $\beta\in(0,1)$. We will denote 
	\[
	\begin{aligned}
		\mathcal{P}_{k,\beta}(\xi):&=\{\Theta=\Theta_{org}+\sqrt{-1}\partial\overline{\partial}\varphi>0 \mid \text{ $\varphi\in C^{k+2,\beta}(X,\Lambda^{n-2,n-2}_{\mathbb{R}})$}\},\\
		\mathcal{S}_{k,\beta}(\xi,\mu):&=\{\Theta\in \mathcal{P}_{k,\beta}(\xi)\mid \text{$\omega^{n}_{\Theta}=C\mu$ for some positive constant $C>0$}\}.
	\end{aligned}
	\]
	And denote
	\[
	\begin{aligned}
		\mathcal{E}^{k+2,\beta}(X,\mathbb{R}):&=\{w\in C^{k+2,\beta}(X,\mathbb{R})\mid \int_{X}{w\mu}=0\},\\
		\mathcal{E}^{k,\beta}(X,\Lambda^{n,n}_{\mathbb{R}}):&=\{\Phi\in C^{k,\beta}(X,\Lambda^{n,n}_{\mathbb{R}})\mid \int_{X}{\Phi}=0\}
	\end{aligned}
	\]
	for every positive integer $k\in [n+4,+\infty)\cap\mathbb{Z}$ and every $\beta\in (0,1)$. Now we define the operator 
	\[
	\begin{aligned}
		G_{\alpha}:\mathcal{P}_{k,\beta}(\xi)&\times \mathcal{E}^{k+2,\beta}(X,\mathbb{R})\longrightarrow \mathcal{E}^{k,\beta}(X,\Lambda^{n,n}_{\mathbb{R}})\\
		(\Theta_{0}&,w)\mapsto \omega^{n}_{\Theta_{w}}-(\int_{X}{\omega^{n}_{\Theta_{w}}})\mu. 
	\end{aligned}
	\]
	Here 
	\[
	\Theta_{w}=\Theta_{0}+\sqrt{-1}\partial\overline{\partial}w\wedge\alpha^{n-2}.
	\]
	For any $\Theta_{0}\in \mathcal{P}_{k,\beta}(\xi)$( we extend these operators to $C^{k,\beta}$ class for the time being), the equation 
	\[
	G_{\alpha}(\Theta_{0},u)=0
	\]
	holds if and only if 
	\[
	R_{\alpha}(\Theta_{0})=\Theta_{u}.
	\]
	Now we claim that 
	\[
	G^{-1}_{\alpha}(\{0\})\hookrightarrow \mathcal{P}_{k,\beta}(\xi)\times \mathcal{E}^{k+2,\beta}(X,\mathbb{R})
	\]
	is a Banach-Finsler submanifold( the proof of the claim is similar to that in the second part of the series of our papers). And we notice that $u$( in Proposition \ref{prop-welldefined-correction}) and thus $R_{\alpha}$ is $C^{1}$-dependent on $\Theta_{0}$ with respect to the $C^{k,\beta}$ and $C^{k+2,\beta}$ norm of forms $\Theta_{0}$ and functions $v$, respectively. As this $C^{1}$-continuity is true for every $k\in\mathbb{Z}\cap[n+4,+\infty)$, we obtain the continuity of $R_{\alpha}$ with respect to the topology of smooth forms. Hence the correction functional $C_{\alpha}$ also depends continuously on $\Theta_{0}$ with respect to the same topology.
\end{proof}
By the uniqueness part of Proposition \ref{prop-welldefined-correction}, it is clear that 
\[
R_{\alpha}(\Theta_{0})=\Theta_{0},\quad \text{and}\quad C(\Theta_{0})=C_{\alpha}(\Theta_{0}),
\]
for every $\Theta_{0}\in \mathcal{S}(\xi,\mu)$. And we apply this observation to obtain the following main theorem.

\begin{theorem}\label{thm-S-contractible-proof-mention}
	The solution space $\mathcal{S}(\xi,\mu)$ is a strong deformation retract of the convex cone $\mathcal{P}(\xi)$. Moreover, it is contractible.
\end{theorem}

\begin{proof}
	By the convexity of $\mathcal{P}(\xi)$, the homotopy 
	\[
	\begin{aligned}
		SDR_{\alpha}: \mathcal{P}(\xi)\times[0,1]&\longrightarrow \mathcal{P}(\xi)\\
		(\Theta_{0},t)\mapsto &(1-t)\Theta_{0}+tR_{\alpha}(\Theta_{0}),
	\end{aligned}
	\]
	is well-defined and continuous for a fixed K\"ahler form $\alpha$ by Lemma \ref{lem-correction-oprt-contin}. Moreover, by the remark before the Theorem \ref{thm-S-contractible-proof-mention}, we see that $\mathcal{S}(\xi,\mu)$ is exactly the fixed part and image of the homotopy $SDR_{\alpha}$. By the fact that 
	\[
	\iota:\mathcal{S}(\xi,\mu)\hookrightarrow \mathcal{P}(\xi)
	\] 
	is endowed with subspace topology and the fact that 
	\[
	\left\{
	\begin{aligned}
		&SDR_{\alpha}(\Theta_{0},0)=\Theta_{0},\quad\text{for any $\Theta_{0}\in \mathcal{P}(\xi)$},\\
		&SDR_{\alpha}(\Theta_{0},1)=R_{\alpha}(\Theta_{0})\in \mathcal{S}(\xi,\mu),\quad \text{for any $\Theta_{0}\in \mathcal{P}(\xi)$},\\
		&SDR_{\alpha}(\Theta_{0},t)=\Theta_{0}, \quad \text{for any $\Theta_{0}\in \mathcal{S}(\xi,\mu)$ and any $t\in [0,1]$},
	\end{aligned}
	\right.
	\]
	we see that $SDR_{\alpha}$ is a strong deformation retract of $\mathcal{P}(\xi)$ onto $\mathcal{S}(\xi,\mu)$ by the continuity of $SDR_{\alpha}$. 
	
	By use of $R_{\alpha}$, we define the contraction 
	\[
	\begin{aligned}
		Ctr_{\alpha}:\mathcal{S}(\xi,\mu)&\times [0,1]\longrightarrow  \mathcal{S}(\xi,\mu)\\
		(\Theta&,t)\mapsto R_{\alpha}((1-t)\Theta+t\Theta_{0}).
	\end{aligned}
	\]
	The continuity of $Ctr_{\alpha}$ with respect to $\Theta\in\mathcal{S}(\xi,\mu)$, follows from the continuity of $R_{\alpha}$ with respect to $\Theta\in\mathcal{P}(\xi)$. Then we notice that 
	\[
	\left\{
	\begin{aligned}
		&Ctr_{\alpha}(\Theta,0)=\Theta,\quad \text{for any $\Theta\in\mathcal{S}(\xi,\mu)$,}\\
		&Ctr_{\alpha}(\Theta,1)=\Theta_{0},\quad \text{for any $\Theta\in \mathcal{P}(\xi)$,}\\
		&Ctr_{\alpha}(\Theta_{0},t)=\Theta_{0},\quad \text{for any $t\in[0,1]$.}
	\end{aligned}
	\right.
	\]
	Therefore, $Ctr_{\alpha}$ is indeed a contraction of $\mathcal{S}(\xi,\mu)$ to $\{\Theta_{0}\}\subset \mathcal{S}(\xi,\mu)$.
	
	Hence the proof is complete. 
\end{proof}

Now we dive deeper into the properties of the functional $C_{\alpha}$.

\begin{lemma}\label{lem-C_a-between}
	Under the assumptions above, for every $\Theta_{0}\in\mathcal{P}(\xi)$,
	\[
	\min_{ X}{\big(\frac{\omega^{n}_{\Theta_{0}}}{\mu}\big)}\leqslant C_{\alpha}(\Theta_{0})\leqslant \max_{ X}{\big(\frac{\omega^{n}_{\Theta_{0}}}{\mu}\big)}.
	\]
\end{lemma}
\begin{proof}
	As $X$ is a compact manifold, every continuous real-valued function on $X$ has a minimum point and a maximum point. Now we assume that 
	\[
	R_{\alpha}(\Theta_{0})=\Theta_{u}.
	\]
	At the minimum point $x_{0}$ of $u$, the form $\sqrt{-1}\partial\overline{\partial}u$ is semi-positive at $x_{0}$. And 
	\[
	\Theta_{u}(x_{0})\geqslant \Theta_{0}(x_{0}).
	\]
	If we refer the eigenvalues of $\Theta_{u}$ and $\Theta_{0}$ at $x_{0}$ with respect to $\omega^{n}$( $\omega$ is a Hermitian metric such that $\omega^{n}=\mu$) as $\{\lambda_{i,u}\}_{i=1,...,n}$ and $\{\lambda_{i,0}\}_{i=1,...,n}$. Then by the discussion of Fu, Wang and Wu in \cite{FWW10}, we notice that 
	\[
	\begin{aligned}
		\min_{X}{\big(\frac{\omega^{n}_{\Theta_{0}}}{\mu}\big)}&\leqslant \big(\frac{\omega^{n}_{\Theta_{0}}}{\mu}\big)(x_{0})\\
		&=(\Pi^{n}_{i=1}{\lambda_{i,0}})^{\frac{1}{n-1}}\\
		&\leqslant (\Pi^{n}_{i=1}{\lambda_{i,u}})^{\frac{1}{n-1}}\\
		&=\big(\frac{\omega^{n}_{\Theta_{u}}}{\mu}\big)(x_{0})\\
		&=C_{\alpha}(\Theta_{0}).
	\end{aligned}
	\]
	For the upper bound of $C_{\alpha}(\Theta_{0})$, a similar consideration of the maximum point of $u$ suffices. Thus the proof is complete.
\end{proof}

Moreover, we have the following observation.

\begin{proposition}\label{prop-M=sup(min())}
	We have 
	\[
	M(\xi,\mu)=\sup_{\Theta_{0}\in \mathcal{P}(\xi)}{\min_{X}{\big(\frac{\omega^{n}_{\Theta_{0}}}{\mu}\big)}}.
	\]
\end{proposition}
\begin{proof}
	As
	\[
	\mathcal{S}(\xi,\mu)\subset \mathcal{P}(\xi),
	\]
	we obtain that 
	\[
	\begin{aligned}
		\sup_{\Theta_{0}\in \mathcal{P}(\xi)}{\min_{X}{\big(\frac{\omega^{n}_{\Theta_{0}}}{\mu}\big)}}&\geqslant \sup_{\Theta_{0}\in \mathcal{S}(\xi,\mu)}{\min_{X}{\big(\frac{\omega^{n}_{\Theta_{0}}}{\mu}\big)}}\\
		&=\sup_{\Theta_{0}\in \mathcal{S}(\xi,\mu)}{\big(\frac{\omega^{n}_{\Theta_{0}}}{\mu}\big)}\\
		&=M(\xi,\mu).
	\end{aligned}
	\]
	Notice that for every $\Theta_{0}\in\mathcal{P}(\xi)$, 
	\[
	\Theta_{u}=R_{\alpha}(\Theta_{0})\in\mathcal{S}(\xi,\mu). 
	\]
	Then by Lemma \ref{lem-C_a-between}, we deduce that 
	\[
	\begin{aligned}
		\sup_{\Theta_{0}\in \mathcal{P}(\xi)}{\min_{X}{\big(\frac{\omega^{n}_{\Theta_{0}}}{\mu}\big)}}&\leqslant \sup_{\Theta_{0}\in \mathcal{P}(\xi)}{C_{\alpha}(\Theta_{0})}\\
		&= \sup_{\Theta_{0}\in \mathcal{S}(\xi,\mu)}{C(\Theta_{0})}\\
		&=M(\xi,\mu).
	\end{aligned}
	\]
	Therefore, the equality in the proposition holds.
\end{proof}

Similarly, we have the following a priori characterization of $m(\xi,\mu)$. 
\begin{proposition}\label{prop-m=inf(sup())}
	We have 
	\[
	m(\xi,\mu)=\inf_{\Theta_{0}\in \mathcal{P}(\xi)}{\max_{X}{\big(\frac{\omega^{n}_{\Theta_{0}}}{\mu}\big)}}.
	\]
\end{proposition}

As a first step towards the main theorem, we make the following claim.

\begin{proposition}\label{pro-M-finite}
	The solution space $\mathcal{S}(\xi,\mu)$ is always non-empty in our setting and 
	\[
	0<M(\xi,\mu)<+\infty.
	\]
\end{proposition}

\begin{proof}
	$Step\,1$. By Proposition \ref{prop-welldefined-correction}, for any $\Theta_{0}\in \mathcal{P}(\xi)$, 
	\[
	R_{\alpha}(\Theta_{0})\in \mathcal{S}(\xi,\mu),\quad \text{and} \quad C(R_{\alpha}(\Theta_{0}))=C_{\alpha}(\Theta_{0})>0.
	\] 
	Therefore, $\mathcal{S}(\xi,\mu)$ is non-empty and
	\[
	M(\xi,\mu)>0.
	\]
	$Step\,2$. Let us fix a class $\kappa\in \mathcal{K}(X)$. Assume that $\Theta_{0}\in \mathcal{S}(\xi,\mu)$, i.e., 
	\[
	\omega^{n}_{\Theta_{0}}=C(\Theta_{0})\mu.
	\]
	By Yau's solution to the complex Monge-Amp\`ere equation on compact K\"ahler manifolds in \cite{Yau78}, there is a unique $\omega_{k}\in\kappa$, such that 
	\[
	\omega^{n}_{k}=C(\omega^{n-1}_{k})\mu.
	\]
	We notice that 
	\[
	C(\omega^{n-1}_{k})=\frac{\int_{X}{\omega^{n}_{k}}}{\int_{X}{\mu}}=\kappa^{n},
	\]
	where $\kappa^{n}$ is the top self-intersection number of the class $\kappa$. Now we estimate the intersection number $(\xi\cdot \kappa)$.
	\[
	\begin{aligned}
		(\xi\cdot \kappa)&=\int_{X}{\Theta_{org}\wedge\omega_{k}}\\
		&=\int_{X}{\Theta_{0}\wedge \omega_{k}}\\
		&\geqslant \int_{X}{\big(\frac{\omega^{n}_{\Theta_{0}}}{\omega^{n}_{k}}\big)^{\frac{n-1}{n}}\omega^{n}_{k}}\\
		&=\int_{X}{\big(\frac{C(\Theta_{0})}{\kappa^{n}}\big)^{\frac{n-1}{n}}\omega^{n}_{k}}\\
		&=\big(\frac{C(\Theta_{0})}{\kappa^{n}}\big)^{\frac{n-1}{n}}\int_{X}{\omega^{n}_{k}}\\
		&=\big(\frac{C(\Theta_{0})}{\kappa^{n}}\big)^{\frac{n-1}{n}}\kappa^{n}\\
		&=C(\Theta_{0})^{\frac{n-1}{n}}(\kappa^{n})^{\frac{1}{n}}.
	\end{aligned}
	\]
	Therefore, we obtain that 
	\begin{equation}\label{eq-coarse-M-estimate}
		C(\Theta_{0})\leqslant \big(\frac{(\xi\cdot \kappa)}{(\kappa^{n})^{\frac{1}{n}}}\big)^{\frac{n}{n-1}}.
	\end{equation}
	Notice that the right-hand side of the inequality (\ref{eq-coarse-M-estimate}) is independent of the choice of $\Theta_{0}\in \mathcal{S}(\xi,\mu)$. By taking the supremum of the left-hand side with respect to $\Theta_{0}\in \mathcal{S}(\xi,\mu)$, we find that 
	\[
	M(\xi,\mu)\leqslant \big(\frac{(\xi\cdot \kappa)}{(\kappa^{n})^{\frac{1}{n}}}\big)^{\frac{n}{n-1}}<\infty.
	\]
	And the proof is complete.
\end{proof}

In the following discussion, the assumption 
\[
n=\dim_{\mathbb{C}}{X}\geqslant 3
\]
is necessary. Now we have made $m(\xi,\mu)$ representable in terms of $\Theta_{0}\in \mathcal{P}(\xi)$ thanks to Proposition \ref{prop-m=inf(sup())}. In order to determine $m(\xi,\mu)$, we need a point-wise decreasing lemma for volume forms. 

Before we present the key lemma in the proof of Theorem \ref{thm-inf-zero}, we make some preparations for it. Let $(X,\omega)$( $n=\dim_{\mathbb{C}}{X}\geqslant 3$) be a compact complex Hermitian manifold with a smooth volume form $\mu$. Assume that $\Theta$ is a smooth positive $(n-1,n-1)$-form. For a closed subset $K$ compactly supported in a holomorphic coordinate chart $(U,z)$ of $X$, such that $K^{\circ}$ is a domain in $U$. Denote
\[
D_{\mu}(\Theta)=\big(\frac{\omega^{n}_{\Theta}}{\mu}\big)^{n-1},
\]
for every smooth positive $(n-1,n-1)$-form $\Theta$ on $X$. 

\begin{lemma}\label{lem-key-to-decrease-C}
	Let $X$, $U$, $K$, $\mu$ and $\Theta$ be as above. Then for any 
	\[
	0<\rho<1,\quad \eta>0,
	\]
	there is a smooth real $(n-2,n-2)$-form $\varphi$ compactly supported in $U$, such that 
	\[
	\left\{
	\begin{aligned}
		&\widetilde{\Theta}=\Theta+\sqrt{-1}\partial\overline{\partial}\varphi>0,\\
		&D_{\mu}(\widetilde{\Theta})\leqslant D_{\mu}(\Theta)+\eta \quad \text{over $X$},\\
		&D_{\mu}(\widetilde{\Theta})\leqslant \rho D_{\mu}(\Theta)+\eta \quad \text{on $K$.}
	\end{aligned}
	\right.
	\]
\end{lemma}
As the proof of Lemma \ref{lem-key-to-decrease-C} is rather long, we postpone it to the end of this section. I hope that the reader would have gained enough motivation to read it then. 

With the help of Lemma \ref{lem-key-to-decrease-C}, we obtain the following fact.

\begin{corollary}\label{cor-of-key-lemma-prove-m=0}
	Assume that $X$ is a compact complex manifold such that 
	\[
	n=\dim_{\mathbb{C}}{X}\geqslant 3,
	\]
	and let $\Theta_{0}$ be a smooth positive $(n-1,n-1)$-form. For every positive smooth volume form $\mu$, there exist smooth real $(n-2,n-2)$-forms $\varphi_{j}$ with 
	\[
	\left\{
	\begin{aligned}
		&\Theta_{j}=\Theta_{0}+\sqrt{-1}\partial\overline{\partial}\varphi_{j},\\
		&\sup_{X}{\frac{\omega^{n}_{\Theta_{j}}}{\mu}}\rightarrow 0.
	\end{aligned}
	\right.
	\]
\end{corollary}

\begin{proof}
	Choose finitely many holomorphic coordinate charts $\{(U_{l},z_{l})\}^{m}_{l=1}$ covering $X$ with compact subsets 
	\[
	K_{l}\subset\subset U_{l},\quad 1\leqslant l\leqslant m,
	\]
	such that $K^{\circ}_{l}$ is a domain in $U_{l}$ for every $l\in[1,m]\cap \mathbb{Z}$, and that 
	\[
	\cup^{m}_{l=1}{K_{l}}=X.
	\] 
	Denote 
	\[
	B_{0}=\max_{X}{D_{\mu}(\Theta_{0})}.
	\]
	For $0<\tau<1$, set 
	\[
	\rho=\frac{\tau}{4(B_{0}+1)},\quad \text{and} \quad \eta=\frac{\tau}{4m}.
	\]
	Let us construct $\Theta_{1}$ step by step. Set 
	\[
	\Theta^{(0)}=\Theta_{0},
	\]
	apply Lemma \ref{lem-key-to-decrease-C} successively to $(K_{l},U_{l})$ for $1\leqslant l\leqslant m$. At every stage, 
	\[
	\max_{X}{D_{\mu}(\Theta^{(l)})}\leqslant B_{0}+l\eta<B_{0}+\frac{\tau}{4}<B_{0}+1.
	\]
	For each $x\in X$, choose the first index $l$ with $x\in K_{l}$. At $l$-th step, we have 
	\[\begin{aligned}
		D_{\mu}(\Theta^{(l)})(x)&\leqslant \rho D_{\mu}(\Theta^{(l-1)})+\eta\\
		&\leqslant \rho (1+B_{0})+\eta.
	\end{aligned}
	\] 
	The remaining steps increase the value at $x$ by at most $(m-l)\eta$. By the arbitrariness of $x\in X$, we find that 
	\[
	\begin{aligned}
		\max_{X}{D_{\mu}(\Theta^{(m)})}&\leqslant \rho(1+B_{0})+m\eta\\
		&= \frac{\tau}{4}+\frac{\tau}{4}\\
		&=\frac{\tau}{2}.
	\end{aligned}
	\] 
	Choose a sequence $\{\tau_{j}\}_{j\in \mathbb{N}}$ decreasing to $0$, and notice that $D_{\mu}$ is the $(n-1)$-st power of the root-volume operator. Hence we can find for each $\tau_{j}$ a $\Theta_{j}=\Theta_{\varphi_{j}}$, such that 
	\[
	\sup_{X}{\frac{\omega^{n}_{\Theta_{j}}}{\mu}}< \tau^{\frac{1}{n-1}}_{j}.
	\]
	Now the proof is complete.
\end{proof}

Now we can prove the main theorem. 
\begin{theorem}\label{thm-m=0-proof-mention}
	Assume $(X,\alpha)$ is a connected compact K\"ahler manifold such that 
	\[
	n=\dim_{\mathbb{C}}{X}\geqslant 3.
	\]
	Fix a smooth volume form $\mu$ on $X$ such that 
	\[
	\int_{X}{\mu}=1.
	\]
	Then for each $[\Theta_{org}]\in \mathcal{B}(X)$, we have 
	\[
	m([\Theta_{org}],\mu)=\inf_{\Theta\in \mathcal{S}(\xi,\mu)}{C(\Theta)}=0.
	\]
	In particular, the infimum is never attained by a smooth positive solution.
\end{theorem}

\begin{proof}
	Apply Corollary \ref{cor-of-key-lemma-prove-m=0} to $\Theta_{0}\in \mathcal{P}(\xi)$, and apply the correction operator $R_{\alpha}$ to each $\Theta_{j}$. Then by Lemma \ref{lem-C_a-between}, we see that 
	\[
	0<C_{\alpha}(\Theta_{j})=C(R_{\alpha}(\Theta_{j}))\leqslant \max_{X}{\frac{\omega^{n}_{\Theta_{j}}}{\mu}}\rightarrow 0.
	\]
	And 
	\[
	m(\xi,\mu)=0,
	\]
	is a direct result of the fact that $R_{\alpha}(\Theta_{j})\in \mathcal{S}(\xi,\mu)$. As every $\Theta\in \mathcal{S}(\xi,\mu)$ has positive volume, the infimum $0$ can never be attained by a solution. Now the proof is complete.
\end{proof}

Now we give the proof of the key lemma.
\begin{proof}[Proof of Lemma \ref{lem-key-to-decrease-C}]
	$Step\,1$. For holomorphic coordinate chart $(U,z)$. The smooth positive $(n-1,n-1)$-form $\Theta$ can be represented by a functional $n\times n$ positive definite Hermitian matrix 
	\[
	(\Theta_{i\bar{j}})=\begin{pmatrix}
		\Theta_{1\bar{1}}& \Theta_{1\bar{2}}&...& \Theta_{1\bar{n}}\\
		\Theta_{2\bar{1}}& \Theta_{2\bar{2}}&...& \Theta_{2\bar{n}}\\
		...&...&...&...\\
		\Theta_{n\bar{1}}& \Theta_{n\bar{2}}&...& \Theta_{n\bar{n}}
	\end{pmatrix}
	\]  
	in view of the identity 
	\[
	\Theta=\sum_{i,j=1}^{n}{\Theta_{i\bar{j}}\widehat{\sqrt{-1}dz^{i}\wedge d\bar{z}^{j}}}.
	\]
	Here 
	\[
	\widehat{\sqrt{-1}dz^{i}\wedge d\bar{z}^{j}}
	\] 
	is a $(n-1,n-1)$-form is defined by  
	\[
	\widehat{\sqrt{-1}dz^{i}\wedge d\bar{z}^{j}}=\left\{
	\begin{aligned}
		&\sqrt{-1}^{n-1}dz^{1}\wedge d\bar{z}^{1}\wedge...\wedge \widehat{dz^{i}}\wedge d\bar{z}^{i}\wedge... dz^{j}\wedge\widehat{d\bar{z}^{j}}\wedge...\wedge dz^{n}\wedge d\bar{z}^{n},\text{ $i<j$, }\\
		&\sqrt{-1}^{n-1}dz^{1}\wedge d\bar{z}^{1}\wedge...\wedge\widehat{dz^{i}}\wedge \widehat{d\bar{z}^{i}}\wedge...\wedge dz^{n}\wedge d\bar{z}^{n},\text{ \qquad \qquad \quad \quad $i=j$, }\\
		&\sqrt{-1}^{n+1}dz^{1}\wedge d\bar{z}^{1}\wedge... dz^{j}\wedge\widehat{d\bar{z}^{j}}\wedge...\wedge \widehat{dz^{i}}\wedge d\bar{z}^{i}\wedge...\wedge dz^{n}\wedge d\bar{z}^{n},\text{ $i>j$. }
	\end{aligned}
	\right.
	\]
	This kind of viewpoint originates from the work of Michelsohn, Fu, Wang, Wu and Popovici in \cite{Mic82,FWW15,Popv15}, and it has a broad influence in non-K\"ahler geometry. Notice that there exists a $g\in C^{\infty}(U,\mathbb{R})$, such that 
	\[
	\mu=e^{g}\sqrt{-1}^{n}dz^{1}\wedge d\bar{z}^{1}\wedge dz^{2}\wedge d\bar{z}^{2}\wedge ...\wedge dz^{n}\wedge d\bar{z}^{n}
	\]
	with respect to the local holomorphic coordinates $z$ in the chart $(U,z)$. In particular, we have 
	\[
	D_{\mu}(\Theta)=\frac{1}{(n-1)!}[\frac{n!}{(n-1)!}e^{-g}\det(\Theta_{i\bar{j}})^{\frac{1}{n-1}}]^{n-1}=\frac{n^{n-1}}{(n-1)!}e^{-(n-1)g}\det(\Theta_{i\bar{j}})
	\]
	on $U$. Write the Hermitian matrix $(\Theta_{i\bar{j}})$ in block form 
	\[
	(\Theta_{i\bar{j}})=\begin{pmatrix}
		q&b^{\ast} \\
		b&C
	\end{pmatrix}
	\]
	where $q$ is a scalar, $b$ is an $(n-1)\times 1$ matrix, $b^{\ast}$ the conjugate transpose of $b$ and $C$ is an $(n-1)\times(n-1)$ matrix. By $\ast$-congruence transformation, we notice that 
	\[
	\begin{pmatrix}
		1&0\\
		-\frac{b}{q}&\mathbb{I}_{n-1}
	\end{pmatrix}
	\begin{pmatrix}
		q&b^{\ast}\\
		b&C
	\end{pmatrix}
	\begin{pmatrix}
		1&-\frac{b^{\ast}}{q}\\
		0&\mathbb{I}_{n-1}
	\end{pmatrix}
	=
	\begin{pmatrix}
		q&0\\
		0&C-\frac{bb^{\ast}}{q}
	\end{pmatrix}
	>0
	\]
	In particular, we denote 
	\[
	S_{\Theta}=C-\frac{bb^{\ast}}{q}>0
	\]
	as the Schur complement with respect to the block induced by $\Theta$. Choose $\chi\in C^{\infty}_{c}(U,[0,1])$, such that 
	\[
	\chi|_{K'}=1.
	\]
	Here 
	\[
	K\subset K'^{\circ}\subset\subset U.
	\]
	Put 
	\[
	a=\sqrt{1-\rho}\in(0,1).
	\]
	For $s\in \mathbb{R}$, let 
	\[
	\begin{aligned}
		&J(s)=\begin{pmatrix}
			\cos s&\sin s&0&...&0\\
			\sin s&-\cos s&0&...&0\\
			0&0&0&...&0\\
			0&0&0&...&0
		\end{pmatrix}_{(n-1)\times(n-1)},\\
		&B(x,s)=\begin{pmatrix}
			0&0_{1\times (n-1)}\\
			0_{(n-1)\times 1}&aS^{\frac{1}{2}}_{\Theta}J(s)S^{\frac{1}{2}}_{\Theta}\\
		\end{pmatrix}_{n\times n}.
	\end{aligned}
	\]
	The square root 
	\[
	S^{\frac{1}{2}}_{\Theta}=\frac{1}{2\pi \sqrt{-1}}\oint_{S(a',r)}{z^{\frac{1}{2}}(z\mathbb{I}_{n}-S_{\Theta})^{-1}dz},
	\]
	where $S(a', r)$ is the circle centered at $a$ with radius $r$ in $\mathbb{C}$. Here 
	\[
	\begin{aligned}
		a'&=\frac{\sup_{x\in U} \max_{\lambda\in \sigma(S_{\Theta}(x))}{\lambda}+\inf_{x\in U}\min_{\lambda\in\sigma(S_{\Theta}(x))}{\lambda}}{2},\\
		r&=\frac{\sup_{x\in U}\max_{\lambda\in \sigma(S_{\Theta}(x))}{\lambda}}{2}.
	\end{aligned}
	\]
	The $a'$ and $r$ above are well-chosen, so that $S(a',r)$ is strictly contained in the half plane $\{x\in\mathbb{C}\mid \text{Re \,}x>0\}$, and the open disc $D(a',r)$ contains all the possible eigenvalues of $S_{\Theta}$ over $U$. It is clear that $S^{\frac{1}{2}}_{\Theta}$ depends smoothly on $x$ due to the strict positivity of $S_{\Theta}$. Denote 
	\[
	\begin{aligned}
		(\Theta'_{i\bar{j}})&=(\Theta_{i\bar{j}})+\chi B(x,s)\\
		&=\begin{pmatrix}
			q&b^{\ast}\\
			b&C+a\chi S^{\frac{1}{2}}_{\Theta} J(s) S^{\frac{1}{2}}_{\Theta}
		\end{pmatrix}\\
		&>0.
	\end{aligned}
	\]
	Notice that 
	\[
	\begin{aligned}
		S_{\Theta'}&=C+a\chi S^{\frac{1}{2}}_{\Theta} J(s) S^{\frac{1}{2}}_{\Theta}-\frac{bb^{\ast}}{q}\\
		&=S_{\Theta}+a\chi S^{\frac{1}{2}}_{\Theta} J(s) S^{\frac{1}{2}}_{\Theta}\\
		&=S^{\frac{1}{2}}_{\Theta} (\mathbb{I}_{n-1}+a\chi J(s)) S^{\frac{1}{2}}_{\Theta}.
	\end{aligned}
	\]
	
	Now we give the estimate of $(\Theta'_{i\bar{j}})$. By the congruence transformation, we have 
	
	\[
	(\Theta_{i\bar{j}})=\begin{pmatrix}
		1&0_{1\times (n-1)}\\
		\frac{b}{q}&\mathbb{I}_{n-1}
	\end{pmatrix}
	\begin{pmatrix}
		q&0_{1\times (n-1)}\\
		0_{(n-1)\times 1}&S_{\Theta}
	\end{pmatrix}
	\begin{pmatrix}
		1&0_{1\times (n-1)}\\
		\frac{b}{q}&\mathbb{I}_{n-1}
	\end{pmatrix}^{\ast},		
	\]
	and 
	\[  
	\begin{aligned}
		(\Theta'_{i\bar{j}})&=\begin{pmatrix}
			1&0_{1\times (n-1)}\\
			\frac{b}{q}&\mathbb{I}_{n-1}
		\end{pmatrix}
		\begin{pmatrix}
			q&0_{1\times (n-1)}\\
			0_{(n-1)\times 1}& S^{\frac{1}{2}}_{\Theta} (\mathbb{I}_{n-1}+a\chi J(s)) S^{\frac{1}{2}}_{\Theta}
		\end{pmatrix}
		\begin{pmatrix}
			1&0_{1\times (n-1)}\\
			\frac{b}{q}&\mathbb{I}_{n-1}
		\end{pmatrix}^{\ast}\\
		&\geqslant \begin{pmatrix}
			1&0_{1\times (n-1)}\\
			\frac{b}{q}&\mathbb{I}_{n-1}
		\end{pmatrix} 
		\begin{pmatrix}
			q&0_{1\times (n-1)}\\
			0_{(n-1)\times 1}& S^{\frac{1}{2}}_{\Theta} (\mathbb{I}_{n-1}-a\mathbb{I}_{n-1}) S^{\frac{1}{2}}_{\Theta}
		\end{pmatrix}
		\begin{pmatrix}
			1&0_{1\times (n-1)}\\
			\frac{b}{q}&\mathbb{I}_{n-1}
		\end{pmatrix}^{\ast}\\
		&\geqslant \begin{pmatrix}
			1&0_{1\times (n-1)}\\
			\frac{b}{q}&\mathbb{I}_{n-1}
		\end{pmatrix} 
		\begin{pmatrix}
			(1-a)q&0_{1\times (n-1)}\\
			0_{(n-1)\times 1}& (1-a)S_{\Theta} 
		\end{pmatrix}
		\begin{pmatrix}
			1&0_{1\times (n-1)}\\
			\frac{b}{q}&\mathbb{I}_{n-1}
		\end{pmatrix}^{\ast}\\
		&=(1-a)(\Theta_{i\bar{j}}).
	\end{aligned}
	\]
	
	And we find that 
	\[
	\begin{aligned}
		\det (\Theta'_{i\bar{j}})&=
		\det \begin{pmatrix}
			1&0_{1\times (n-1)}\\
			\frac{b}{q}&\mathbb{I}_{n-1}
		\end{pmatrix}  q\det(S^{\frac{1}{2}}_{\Theta})\det(\mathbb{I}_{n-1}+a\chi J(s))\det (S^{\frac{1}{2}}_{\Theta}) 
		\det\begin{pmatrix}
			1&0_{1\times (n-1)}\\
			\frac{b}{q}&\mathbb{I}_{n-1}
		\end{pmatrix}^{\ast}\\
		&=\det(\mathbb{I}_{n-1}+a\chi J(s))\det(\Theta_{i\bar{j}})\\
		&=\det \begin{pmatrix}
			1+a\chi \cos s &a\chi \sin s & 0_{1\times (n-3)}\\
			a\chi \sin s& 1-a\chi \cos s &0_{1\times (n-3)}\\
			0_{(n-3)\times 1}&0_{(n-3)\times 1}&\mathbb{I}_{n-3}
		\end{pmatrix}
		\det (\Theta_{i\bar{j}}) \\
		&=(1-a^{2}\chi^{2})\det (\Theta_{i\bar{j}}).
	\end{aligned}
	\]
	
	$Step\, 2$. With the help of Step 1, we now construct the target $\widetilde{\Theta}_{i\bar{j}}$ from a potential. Let $W$ be the finite-dimensional space of real $(n-2,n-2)$-forms of constant coefficients involving only $z^{2},z^{3},\,...\,,z^{n}$ with respect to the coordinate chart $(U,z)$. Consider the real linear map 
	\[
	\begin{aligned}
		E:W&\longrightarrow W':=\{\Theta_{n\times n} \in M_{n}(\mathbb{C})\mid \Theta=\Theta^{\ast}\text{, $\Theta_{ij}=0$ if $i=1$ or $j=1$}\}\\
		\phi &\mapsto (\sqrt{-1}dz^{1}\wedge d \bar{z}^{1}\wedge\phi)_{i\bar{j}}
		=\begin{pmatrix}
			0&0_{1\times (n-1)}\\
			0_{(n-1)\times 1}&(\phi_{i\bar{j}}).
		\end{pmatrix}
	\end{aligned}
	\]
	It is clear that $E$ is well defined according to our conventions. Moreover, $E$ is an isomorphism. The injectivity part is a direct result of the definition of $W$. For the surjectivity part, we notice that 
	\[
	\begin{aligned}
		\Psi=\Sigma^{n}_{i,j=1} \Psi_{i\bar{j}}\sqrt{-1}^{n-1}dz^{1}\wedge d\bar{z}^{1}&\wedge \cdots\wedge \widehat{dz^{i}}\wedge d\bar{z}^{i}\wedge \cdots\wedge dz^{j}\wedge \widehat{d\bar{z}^{j}}\wedge \cdots\wedge dz^{n}\wedge d\bar{z}^{n}\\
		=\sqrt{-1}dz^{1}\wedge d\bar{z}^{1}\wedge \big(\Sigma^{n}_{i,j=1}     \Psi_{i\bar{j}}&\sqrt{-1}^{n-2}dz^{2}\wedge d\bar{z}^{2}\wedge ...\wedge \widehat{dz^{i}}\wedge d\bar{z}^{i}\wedge ...\wedge  \\
		&dz^{j}\wedge \widehat{d\bar{z}^{j}}\wedge ...\wedge dz^{n}\wedge d\bar{z}^{n}\big)			
	\end{aligned}
	\]
	for any element $\Psi\in W'$.
	And 
	\[
	\psi=\Sigma^{n}_{i,j=1}\Psi_{i\bar{j}}\sqrt{-1}^{n-2}dz^{2}\wedge d\bar{z}^{2}\wedge ...\wedge \widehat{dz^{i}}\wedge d\bar{z}^{i}\wedge ...\wedge dz^{j}\wedge \widehat{d\bar{z}^{j}}\wedge ...\wedge dz^{n}\wedge d\bar{z}^{n}\in W,
	\]
	i.e.,
	\[
	\Psi=E(\psi).
	\]
	By the arbitrariness of $\Psi$, we find that $E$ is surjective and hence an isomorphism. Set
	\[
	\begin{aligned}
		\Psi(x,s)&=-4E^{-1}B(x,s)\\
		&=-4E^{-1}\begin{pmatrix}
			0&0_{1\times (n-1)}\\
			0_{(n-1)\times 1}&aS^{\frac{1}{2}}_{\Theta} J(s) S^{\frac{1}{2}}_{\Theta}
		\end{pmatrix},\\
		\varphi_{N}(x)&=N^{-2}\chi(x)\Psi(z,N\text{Re\,}{z^{1}}).
	\end{aligned}
	\]
	Notice that $\varphi_{N}$ is a real smooth potential compactly supported in $U$, which makes the smooth-extension of $\varphi_{N}$ by zero to $X$ plausible. Since 
	\[
	\partial \text{Re\,}z^{1}=\frac{dz^{1}}{2},\quad\text{and}\quad \overline{\partial}\text{Re\,}z^{1}=\frac{d\bar{z}^{1}}{2},
	\]
	we see that 
	\[
	\begin{aligned}
		\sqrt{-1}\partial\overline{\partial}\varphi_{N}(x)=\sqrt{-1}\partial\overline{\partial}(&N^{-2}\chi(x)\Psi(x,N\text{Re\,}z^{1}))\\
		=\sqrt{-1}&N^{-2}\partial[\overline{\partial}\chi(x)\wedge\Psi(x,N\text{Re\,}z^{1})+\\
		&\chi(x)(\overline{\partial}_{x}\Psi(x,N\text{Re\,}z^{1})+\frac{\partial\Psi(x,N\text{Re\,}z^{1})}{\partial s}\frac{N}{2}d\bar{z}^{1})]\\
		=\sqrt{-1}&N^{-2}[\partial\overline{\partial}\chi(x)\wedge\Psi(x,N\text{Re\,}z^{1})\\
		&-\overline{\partial}\chi(x)\wedge(\partial_{x}\Psi(x,N\text{Re\,}z^{1})+\frac{\partial\Psi(x,N\text{Re\,}z^{1})}{\partial s}\frac{N}{2}dz^{1})\\
		&+\partial\chi(x)\wedge(\overline{\partial}_{x}\Psi(x,N\text{Re\,}z^{1})+\frac{\partial\Psi(x,N\text{Re\,}z^{1})}{\partial s}\frac{N}{2}d\bar{z}^{1})\\
		&+\chi(x)\partial_{x}\overline{\partial}_{x}\Psi(x,N\text{Re\,}z^{1})+\chi(x)\frac{\partial\overline{\partial}_{x}\Psi(x,N\text{Re\,}z^{1})}{\partial s}\frac{N}{2}dz^{1}\\
		&+\chi(x)\partial_{x}(\frac{\partial\Psi(x,N\text{Re\,}z^{1})}{\partial s}\frac{N}{2}d\bar{z}^{1})\\
		&+\chi(x)\frac{\partial^{2}\Psi(x,N\text{Re\,}z^{1})}{\partial s^{2}}\frac{N^{2}}{4}dz^{1}\wedge d\bar{z}^{1}]
	\end{aligned}
	\]
	\[
	\begin{aligned}
		&=\sqrt{-1}N^{-2}(O(1)+O(N)+\frac{N^{2}}{4}\chi(x)\frac{\partial^{2}\Psi(x,N\text{Re\,}z^{1})}{\partial s^{2}}dz^{1}\wedge d\bar{z}^{1})\\
		&=\frac{1}{4}\sqrt{-1}\chi(x)\frac{\partial^{2}\Psi(x,N\text{Re\,}z^{1})}{\partial s^{2}}\wedge dz^{1}\wedge d\bar{z}^{1}+O(N^{-1})\\
		&=\frac{1}{4}\sqrt{-1}\chi(x)\frac{\partial^{2}}{\partial s^{2}}(-4E^{-1}B(x,N\text{Re\,}z^{1}))\wedge dz^{1}\wedge d\bar{z}^{1}+O(N^{-1})\\
		&=\sqrt{-1}\chi(x)(E^{-1}B(x,N\text{Re\,}z^{1}))\wedge dz^{1}\wedge d\bar{z}^{1}+O(N^{-1})\\
		&=\sqrt{-1}\chi(x)B(x,N\text{Re\,}z^{1})+O(N^{-1}).
	\end{aligned}
	\]
	Hence 
	\[
	(\Theta+\sqrt{-1}\partial\overline{\partial}\varphi_{N})_{i\bar{j}}=\Theta'(x,N\text{Re\,}z^{1})+\varepsilon_{N}(x).
	\]
	Here 
	\[
	\|\varepsilon_{N}\|_{C^{0}}\leqslant \frac{C_{1}}{N},
	\]
	where $C_{1}$ is a positive constant dependent on $\|\Psi\|_{C^{2}}$, $\chi$, $a$, $X$ and independent of $N$. Since $a\in(0,1)$, by the estimate 
	\[
	(\Theta'_{i\bar{j}})\geqslant (1-a)(\Theta_{i\bar{j}}),
	\]
	we find that 
	\[
	(\Theta+\sqrt{-1}\partial\overline{\partial}\varphi_{N})_{i\bar{j}}=\Theta'(x,N\text{Re\,}z^{1})+\varepsilon_{N}(x)>0,
	\]
	for 
	\[
	N>N_{1}:=\frac{C_{1}}{a\min_{x\in U}{\min_{\lambda\in \sigma(\Theta_{i\bar{j}}(x))}{\lambda}}}.
	\]
	And this is the first target estimate. And for any $\delta>0$, we have 
	\begin{equation}\label{eq-key-estmt-in-key-lem}
		\begin{aligned}
			\det(\Theta+\sqrt{-1}\partial\overline{\partial}\varphi_{N})_{i\bar{j}}&=\det(\Theta'_{i\bar{j}}+\varepsilon_{N}(x))\\
			&\leqslant \Pi_{\lambda_{i}\in \sigma(\Theta')\text{ with multiplicity $k_{i}$}}{(\lambda_{i}+\frac{C_{1}}{N})^{k_{i}}}\\
			&\leqslant \det(\Theta'_{i\bar{j}})+\frac{C'_{1}(C_{1},(\Theta_{i\bar{j}}))}{N}\\
			&\leqslant (1-a^{2}\chi^{2})\det(\Theta_{i\bar{j}})+\delta,
		\end{aligned}
	\end{equation}
	if 
	\[
	N>N_2:=\max\{\frac{C'_{1}(C_{1},(\Theta_{i\bar{j}}))}{\delta},N_{1}\}.
	\]
	And we see that 
	\[
	\begin{aligned}
		D_{\mu}(\Theta+\sqrt{-1}\partial\overline{\partial}\varphi_{N})&=\frac{n^{n-1}}{(n-1)!}e^{-(n-1)g}\det(\Theta'_{i\bar{j}}+\varepsilon_{N}(x))\\
		&\leqslant \frac{n^{n-1}}{(n-1)!}e^{-(n-1)g}[(1-a^{2}\chi^{2})\det(\Theta_{i\bar{j}})+\delta]\\
		&=\frac{n^{n-1}}{(n-1)!}e^{-(n-1)g}[(1-a^{2})\det(\Theta_{i\bar{j}})+\delta]\\
		&=\frac{n^{n-1}}{(n-1)!}(1-a^{2})D_{\mu}(\Theta)+\frac{n^{n-1}}{(n-1)!}e^{-(n-1)g}\delta,
	\end{aligned}
	\]
	over $K$ by the choice of $\chi$ when $N>N_{2}$. If we take 
	\[
	\delta=\frac{(n-1)!}{n^{n-1}}\eta\min_{x\in U}{e^{(n-1)g}},
	\]
	we arrive at the third target estimate. For the second estimate, we notice that $\varphi_{N}$ is compactly supported in $U$, it automatically follows outside $U$. And by estimate (\ref*{eq-key-estmt-in-key-lem}), we find that 
	\[
	\begin{aligned}
		D_{\mu}(\Theta+\sqrt{-1}\partial\overline{\partial}\varphi_{N})&=\frac{n^{n-1}}{(n-1)!}e^{-(n-1)g}\det(\Theta+\sqrt{-1}\partial\overline{\partial}\varphi_{N})\\
		&\leqslant \frac{n^{n-1}}{(n-1)!}e^{-(n-1)g}[(1-a^{2}\chi^{2})\det(\Theta_{i\bar{j}})+\delta]\\
		&\leqslant \frac{n^{n-1}}{(n-1)!}e^{-(n-1)g}(\det(\Theta_{i\bar{j}})+\delta)\\
		&\leqslant D_{\mu}(\Theta)+\eta,
	\end{aligned}
	\]
	for $N>N_{2}$. And it is exactly the second target estimate on $U$. Thus we take 
	\[
	\widetilde{\Theta}=\Theta+\sqrt{-1}\partial\overline{\partial}\varphi_{N}
	\]
	for $N>N_{2}$. The proof is thus complete.
\end{proof}
We finally remark that the proof of Lemma \ref{lem-key-to-decrease-C} localizes the idea of Fu, Wang and Wu in the case of a K\"ahler torus $T^{n}$( $n\geqslant 3$) in the paper \cite{FWW10}.

\section{Proof of Theorem \ref{thm-sup-vol}}\label{sec-sup}

We always assume that $X$ is a compact K\"ahler manifold such that 
\[
n=\dim_{\mathbb{C}}{X}\geqslant 3
\] 
in this section.
The proof of the Theorem \ref{thm-sup-vol} is heavily dependent on the transcendental Morse inequality and its equivalent form 
\begin{equation}\label{eq-duality-equivalent-to-transcendental-Morse-inequality-mention}
	\iota(\mathcal{E}^{1,1}_{\partial\overline{\partial}}(X))=\mathcal{B}(X)^{\vee}=\mathcal{E}^{1,1}(X).
\end{equation}
They were proved in the paper \cite{Tos26} of Tosatti. We remark that duality (\ref{eq-duality-equivalent-to-transcendental-Morse-inequality-mention}) implies that the pseudo-effectiveness of an Aeppli or a Bott-Chern $(1,1)$-class can be tested cohomologically on every compact K\"ahler manifold. In particular, by the $\partial\overline{\partial}$-lemma on a compact K\"ahler manifold, we see that a pseudo-effective Aeppli $(1,1)$-class always shares a representative of positive current with a pseudo-effective Bott-Chern $(1,1)$-class. Consequently, $\mathcal{E}^{1,1}_{\partial\overline{\partial}}(X)$ and $\mathcal{E}^{1,1}(X)$ shares the same volume function in view of their duality with $\mathcal{B}(X)$. Now we give the following estimate of $M(\xi,\mu)$ by Theorem \ref{thm-transcendental-Fujita-aprxmt-of-divisor-volume}.

\begin{proposition}\label{prop-M<=volhat}
	Under the assumptions above, 
	\[
	M(\xi,\mu)\leqslant \widehat{vol}(\xi).
	\]
\end{proposition} 

\begin{proof}
	Assume that $\Theta\in \mathcal{S}(\xi,\mu)$, i.e., 
	\[
	\omega^{n}_{\Theta}=C(\Theta)\mu.
	\]
	For a big class $[T]_{\text{BC}}\in Big(X)$, there exists a sequence of modifications $\{\pi_{j}:X_{j}\rightarrow X\}_{j\in \mathbb{N}}$, such that 
	\[
	\pi^{\ast}_{j}[T]_{\text{BC}}=\kappa_{j}+[D_{j}],\quad \text{and} \quad vol([T]_{\text{BC}})-\frac{1}{j}<vol(\kappa_{j})<vol([T]_{\text{BC}}),
	\]
	by Theorem \ref{thm-transcendental-Fujita-aprxmt-of-divisor-volume}. Here $\kappa_{j}$ is a K\"ahler class on $X_{j}$ and $D_{j}$ is an effective real divisor on $X_{j}$ for every $j\in\mathbb{N}$. Choose a smooth volume form $\nu_{j}$ on each $X_{j}$, such that 
	\[
	\int_{X}{\nu_{j}}=1.
	\]
	By Yau's solution of the complex Monge-Amp\`ere equation on compact K\"ahler manifolds, we can find $\omega_{j,\varepsilon}\in\kappa_{j}$, such that 
	\[
	\omega^{n}_{j,\varepsilon}=\frac{vol(\kappa_{j})}{1+\varepsilon}(\pi^{\ast}_{j}\mu+\varepsilon\nu_{j})
	\]
	for every $\varepsilon>0$. Then we estimate
	\begin{equation}\label{eq-coarse-estm-in-prop-M<vol}
		\begin{aligned}
			(\xi\cdot [T]_{\text{BC}})&=\int_{X_{j}}{\pi^{\ast}_{j}(\Theta)\wedge\omega_{j,\varepsilon}}+\int_{D_{j}}{\pi^{\ast}_{j}\Theta}\\
			&\geqslant \int_{X_{j}}{\big(\frac{\pi^{\ast}_{j}\omega^{n}_{\Theta}}{\omega^{n}_{j,\varepsilon}}\big)^{\frac{n-1}{n}}\omega^{n}_{j,\varepsilon}}\\
			&=\int_{X_{j}}{\big(\frac{(1+\varepsilon)C(\Theta)\pi^{\ast}_{j}\mu}{vol(\kappa_{j})(\pi^{\ast}_{j}\mu+\varepsilon\nu_{j})}\big)^{\frac{n-1}{n}}\omega^{n}_{j,\varepsilon}}.
		\end{aligned}
	\end{equation} 
	
	By the arbitrariness of $\varepsilon>0$, we obtain that 
	\[
	\begin{aligned}
		(\xi\cdot [T]_{\text{BC}})&\geqslant \big(\frac{C(\Theta)}{vol(\kappa_{j})}\big)^{\frac{n-1}{n}}vol(\kappa_{j})\\
		&=C(\Theta)^{\frac{n-1}{n}}vol(\kappa_{j})^{\frac{1}{n}}.
	\end{aligned}
	\]
	By the arbitrariness of $j\in \mathbb{N}$, we find that 
	\[
	\begin{aligned}
		C(\Theta)&\leqslant \lim_{j\rightarrow +\infty}{\big(\frac{(\xi\cdot [T]_{\text{BC}})}{vol(\kappa_{j})^{\frac{1}{n}}}\big)^{\frac{n}{n-1}}}\\
		&=\big(\frac{(\xi\cdot [T]_{\text{BC}})}{vol([T]_{\text{BC}})^{\frac{1}{n}}}\big)^{\frac{n}{n-1}}
	\end{aligned}
	\]
	Now we take the infimum of the right-hand side of the above inequality with respect to $[T]_{\text{BC}}\in Big(X)$, we see 
	\[
	C(\Theta)\leqslant \widehat{vol}(\xi).
	\]
	Finally, we obtain the target estimate by taking supremum of the left-hand side of the above inequality with respect to $\Theta\in\mathcal{S}(\xi,\mu)$. 
\end{proof}

We are going to give a new characterization of $M(\xi,\mu)$ here. Let us denote 
\begin{equation*}
	J_{\nu}(T):=\inf_{
		\begin{subarray}{c}
			\text{$\Theta\in P(X)$},\\
			\omega^{n}_{\Theta}\geqslant \nu
		\end{subarray}
	}{\langle T,\Theta \rangle},
\end{equation*}
and $\nu$ is a smooth volume form on $X$ such that 
\[
\int_{X}{\nu}=1.
\]
This setting is useful in Section \ref{sec-corollaries}. We remind the reader that we always denote by $\Theta$ an $(n-1,n-1)$-form in this paper.

For later convenience, we define a new operator $F_{\mu}$.

\begin{definition}\label{def-F-mu}
	Under the setting above, we denote by
	\[
	\begin{aligned}
		F_{\mu}:P(X)&\longrightarrow C^{\infty}(X,\mathbb{R})\\
		\Theta&\mapsto \big(\frac{\omega^{n}_{\Theta}}{\mu}\big)^{\frac{n-1}{n}}.
	\end{aligned}
	\]
	Here 
	\[
	P(X):=\{\Theta\in C^{\infty}(X,\Lambda^{n-1,n-1}_{\mathbb{R}})\mid \Theta>0\}.
	\]
\end{definition}

We mention that the operator $F_{\mu}$ is homogeneous of degree $1$ in the sense that 
\[
F_{\mu}(k\Theta)=kF_{\mu}(\Theta),
\]
for every $k>0$ and every $\Theta\in P(X)$. Then we have an interesting property of $F_{\mu}$.

\begin{proposition}\label{prop-F-mu-concave}
	The $1$-homogeneous operator $F_{\mu}$ is a concave operator, i.e., 
	\[
	tF_{\mu}(\Theta_{0})+(1-t)F_{\mu}(\Theta'_{0})\leqslant F_{\mu}(t\Theta_{0}+(1-t)\Theta'_{0}),
	\]
	for any $t\in [0,1]$ and any $\Theta_{0}$, $\Theta'_{0}\in P(X)$.
\end{proposition}

\begin{proof}
	Assume that $\omega$ is a Hermitian metric on $X$, such that 
	\[
	\omega^{n}=\mu.
	\]
	As $F_{\mu}$ is $1$-homogeneous, we reduce the target inequality to 
	\[
	F_{\mu}(\Theta_{0})+F_{\mu}(\Theta'_{0})\leqslant F_{\mu}(\Theta_{0}+\Theta'_{0}),
	\]
	for any $\Theta_{0}$ and $\Theta'_{0}\in P(X)$. We will check the inequality locally, and we assume that $(U,z)$ is a holomorphic coordinate chart of $X$. In particular, for a $\Theta_{0}\in P(X)$, we have 
	\[
	\begin{aligned}
		\omega&=\Sigma^{n}_{i,j=1}{g_{i\bar{j}}\sqrt{-1}dz^{i}\wedge d\bar{z}^{j}}\\
		\Theta_{0}&=\Sigma^{n}_{i,j=1}{\Theta_{i\bar{j}}\widehat{\sqrt{-1}dz^{i}\wedge d\bar{z}^{j}}}
	\end{aligned}
	\] 
	on $U$ with respect to the holomorphic coordinates $z=(z^{1},\,...,\,z^{n})$ of $(U,z)$. The same convention as that in the proof of Lemma \ref{lem-key-to-decrease-C} is used here. Then on $U$, we locally represent $F_{\mu}(\Theta_{0})$ as 
	\[
	\begin{aligned}
		F_{\mu}(\Theta_{0})&=F_{\mu}(\Sigma^{n}_{i,j=1}{\Theta_{i\bar{j}}\widehat{\sqrt{-1}dz^{i}\wedge d\bar{z}^{j}}})\\
		&=\big(\frac{\det(\Theta_{i\bar{j}})^{\frac{1}{n-1}}}{[(n-1)!]^{n}\det(g_{i\bar{j}})}\big)^{\frac{n-1}{n}}\\
		&=\frac{\det(\Theta_{i\bar{j}})^{\frac{1}{n}}}{(n-1)!\det(g_{i\bar{j}})^{\frac{n-1}{n}}}.
	\end{aligned}
	\]
	by the original work of Fu, Wang and Wu in \cite{FWW10}. Now the concavity of $F_{\mu}$ is locally reduced to 
	\[
	\frac{\det(\Theta_{i\bar{j}})^{\frac{1}{n}}}{(n-1)!\det(g_{i\bar{j}})^{\frac{n-1}{n}}}+\frac{\det(\Theta'_{i\bar{j}})^{\frac{1}{n}}}{(n-1)!\det(g_{i\bar{j}})^{\frac{n-1}{n}}}\leqslant \frac{\det(\Theta_{i\bar{j}}+\Theta'_{i\bar{j}})^{\frac{1}{n}}}{(n-1)!\det(g_{i\bar{j}})^{\frac{n-1}{n}}}
	\]
	for any $\Theta_{0}$, $\Theta'_{0}\in P(X)$. Here $(\Theta'_{i\bar{j}})_{1\leqslant i,j\leqslant n}$ is the local coefficients of $\Theta'_{0}$ with respect to $(U,z)$. Or equivalently, we need to prove that 
	\[
	\det(\Theta_{i\bar{j}})^{\frac{1}{n}}+\det(\Theta'_{i\bar{j}})^{\frac{1}{n}}\leqslant \det(\Theta_{i\bar{j}}+\Theta'_{i\bar{j}})^{\frac{1}{n}},
	\]
	for any positive definite Hermitian matrices $(\Theta_{i\bar{j}})_{1\leqslant i,j\leqslant n}$ and $(\Theta'_{i\bar{j}})_{1\leqslant i,j\leqslant n}$. And this is exactly the Brunn-Minkowski determinantal inequality. It is a well-known result, and we refer the careful readers to \cite{HJ13} for details. As we made no specific choice of the coordinate chart $(U,z)$, the proof is thus complete. 
\end{proof}

\begin{proposition}\label{prop-M=max-J_mu}
	Under the setting above,
	\[
	M(\xi,\mu)^{-\frac{n-1}{n}}=\max_{
		\begin{subarray}{c}
			T\geqslant 0,\,\partial\overline{\partial}T=0,\\
			\xi\cdot [T]_{A}=1
		\end{subarray}
	}{J_{\mu}(T)}.
	\]
	Here $[T]_{A}$ is the Aeppli class of the $(1,1)$-current $T$, i.e.,
	\[
	[T]_{A}=\{T_{b}=T+\partial \overline{b} +\overline{\partial} b\mid b\in D'^{1,0}(X)\}.
	\]
\end{proposition}

\begin{proof}
	For convenience in this proof, we denote 
	\[
	s=M(\xi,\mu)^{\frac{n-1}{n}}.
	\]
	
	$Step\,1$. Assume that $T$ is a $\partial\overline{\partial}$-closed positive $(1,1)$-current such that 
	\[
	\xi\cdot [T]_{A}=1.
	\]
	For $\Theta\in \mathcal{P}(\xi)$, we denote 
	\[
	r=\min_{X}{\big(\frac{\omega^{n}_{\Theta}}{\mu}\big)^{\frac{n-1}{n}}}>0.
	\]
	Since 
	\[
	\langle T,\Theta \rangle=[T]_{\text{A}}\cdot\xi=1,
	\]
	we notice that 
	\[
	r^{-1}\Theta>0,\quad \text{and} \quad \big(\frac{\omega^{n}_{r^{-1}\Theta}}{\mu}\big)^{\frac{n-1}{n}}\geqslant 1.
	\]
	Hence 
	\[
	J_{\mu}(T)\leqslant \langle T,r^{-1}\Theta \rangle =\frac{1}{r}.
	\]
	Taking the supremum of $r$, we see that  
	\[
	\begin{aligned}
		J_{\mu}(T)&\leqslant \frac{1}{s}\\
		&=M(\xi,\mu)^{-\frac{n-1}{n}}, 
	\end{aligned}
	\]
	where the equality follows by Proposition \ref{prop-M=sup(min())}.
	
	$Step\,2$. Fix $t>s$ for the time being. In the Fr\'echet space $C^{\infty}(X,\Lambda^{n-1,n-1}_{\mathbb{R}})$, the subset 
	\[
	U_{t}:=\{\Theta\in C^{\infty}(X,\Lambda^{n-1,n-1}_{\mathbb{R}}) \mid \text{$\Theta>0$ and $\min_{X}{\big(\frac{\omega^{n}_{\Theta}}{\mu}\big)^{\frac{n-1}{n}}}>t$}\}
	\]
	is nonempty, open. Moreover, it is convex due to the concavity of $F_{\mu}$ by Proposition \ref{prop-F-mu-concave}. And we notice that $U_{t}$ is disjoint from the affine space 
	\[
	L:=\Theta_{org}+\text{Im\,}\sqrt{-1}\partial\overline{\partial}\cap C^{\infty}(X,\Lambda^{n-1,n-1}_{\mathbb{R}}),
	\]
	by Proposition \ref{prop-M=sup(min())}. Then there exists a bounded $\mathbb{R}$-linear functional $T:C^{\infty}(X,\Lambda^{n-1,n-1}_{\mathbb{R}})\rightarrow\mathbb{R}$, such that 
	\[
	T(\Theta_{0})>T(\Theta_{1}), \quad \forall \Theta_{0}\in U_{t},\,\forall\Theta_{1}\in L,
	\]
	by the Hahn-Banach separation theorem on the locally convex topological vector space $C^{\infty}(X,\Lambda^{n-1,n-1}_{\mathbb{R}})$. Since 
	\[
	\text{Im\,}\sqrt{-1}\partial\overline{\partial} \cap C^{\infty}(X,\Lambda^{n-1,n-1}_{\mathbb{R}})
	\]
	is a non-trivial linear subspace. By the linearity of $T$, we have  
	\begin{equation}\label{eq-T-vanish-on-Im-ddbar}
		T|_{\text{Im\,}\sqrt{-1}\partial\overline{\partial} \cap C^{\infty}(X,\Lambda^{n-1,n-1}_{\mathbb{R}})}=0,
	\end{equation}
	and $T$ is constant on $L$. 
	If $P$ is smooth and semi-positive, then 
	\[
	U_{t}+kP\subset U_{t}
	\]
	for $k\geqslant 0$. The separation inequality therefore forces 
	\[
	T(P)\geqslant 0.
	\]
	Thus $T$ is a positive $(1,1)$-current on $X$. Now we use the natural pair $\langle-,-\rangle$ to represent the action of $T$ on $\Theta$ in the language of current theory. By (\ref{eq-T-vanish-on-Im-ddbar}), we see that 
	\[
	\sqrt{-1}\partial\overline{\partial}T=0.
	\]
	And for $k>>0$, such that 
	\[
	k\Theta_{org}\in U_{t},
	\]
	we have 
	\[
	\langle T,k\Theta_{org}\rangle =k \langle T,\Theta_{org}\rangle>\langle T,\Theta_{org}\rangle>0.
	\]
	by the choice of $T$. We normalize $T$ so that 
	\[
	\langle T,\Theta_{org} \rangle=\big(\int_{X}{\mu}\big)^{\frac{n-1}{n}}=1,
	\]
	and we still denote it by $T$. It is clear that it still separates $U_{t}$ and $L$. By the assumptions on $T$, 
	\[
	\begin{aligned}
		tJ_{\mu}(T)&:=\inf_{
			\begin{array}{cc}
				\Theta\in P(X),\\
				\big(\frac{\omega^{n}_{\Theta}}{\mu}\big)^{\frac{n-1}{n}}\geqslant 1
		\end{array}}t\langle T,\Theta\rangle \\
		&=\inf_{
			\begin{array}{cc}
				t\Theta\in P(X),\\
				\big(\frac{\omega^{n}_{\Theta}}{\mu}\big)^{\frac{n-1}{n}}\geqslant 1
		\end{array}}\langle T,t\Theta\rangle \\
		&=\inf_{
			\begin{array}{cc}
				t\Theta\in P(X),\\
				\big(\frac{\omega^{n}_{t\Theta}}{\mu}\big)^{\frac{n-1}{n}}\geqslant t
		\end{array}}\langle T,t\Theta\rangle \\
		&=\inf_{\Theta\in U_{t}}{\langle T,\Theta\rangle}\\
		&\geqslant \langle T,\Theta_{org}\rangle\\
		&=1.
	\end{aligned}
	\]
	The set of normalized positive $\partial\overline{\partial}$-closed currents is weakly compact by the mass compactness theorem for positive currents\cite[Proposition 1.23, Chapter 3]{Dem12}. Notice that the inequality 
	\[
	\Theta_{org}\geqslant d\alpha^{n-1},\quad \exists\, d\in\mathbb{R}_{>0},
	\]
	bounds their masses away from $0$. Thus we obtain 
	\[
	\langle T,\alpha^{n-1}\rangle\leqslant \frac{1}{d}\langle T,\Theta_{org}\rangle=\frac{1}{d}
	\]
	as the mass control of $T$. As the normalization with respect to $\Theta_{org}$ and $\ker \partial\overline{\partial}$ are preserved by the weak limit, the functional $J_{\mu}$, defined as the infimum of continuous pairings, is thus an upper semi-continuous functional. Let $\{t_{j}:=s+\frac{1}{j}\}_{j\in\mathbb{N}}$, we can find a subsequence $\{t_{j_{k}}\}_{k\in\mathbb{N}}\subset \{t_{j}\}_{j\in\mathbb{N}}$, such that it corresponds to a convergent subsequence $\{T_{j_{k}}\}_{k\in\mathbb{N}}$ of separating currents. Denote by	$T_{\infty}$ the weak limit of $\{T_{j_{k}}\}_{k\in\mathbb{N}}$. Then it is clear that 
	\[
	J_{\mu}(T_{\infty})\geqslant \frac{1}{s}=M(\xi,\mu)^{-\frac{n-1}{n}}.
	\]
	Combining the results in Step $1$ and Step $2$, we see that 
	\[
	M(\xi,\mu)^{-\frac{n-1}{n}}=\sup_{
		\begin{subarray}{c}
			T\geqslant 0,\,\partial\overline{\partial}T=0,\\
			\xi\cdot [T]_{A}=1
		\end{subarray}
	}{J_{\mu}(T)}.
	\]
	And the supremum of the right-hand side can be attained by a $\partial\overline{\partial}$-closed positive $(1,1)$-current $T_{\infty}$ by the discussion in Step $2$. Moreover, 
	\[
	vol([T_{\infty}]_{\text{A}})^{\frac{1}{n}}\widehat{vol}(\xi)^{\frac{n-1}{n}}=([T_{\infty}]_{\text{A}}\cdot \xi)=\langle T_{\infty},\Theta_{org}\rangle=1
	\]
	by analysis of the limit case in Step 2.
	
	And the proof is finished. 
\end{proof}

\begin{proposition}\label{prop-key-ineq-to-find-sup}
	Under the setting above, we assume that $\pi:Y\rightarrow X$ is a modification between compact K\"ahler manifolds, and that $\kappa$ is a nef and big $(1,1)$-class on $Y$. For every positive $\partial\overline{\partial}$-closed $(1,1)$-current $T$ on $X$, we have 
	\[
	J_{\mu}(T)\leqslant \frac{([T]_{\text{A}}\cdot \pi_{\ast}\kappa^{n-1})}{vol(\kappa)^{\frac{n-1}{n}}}
	\]
\end{proposition}
We remark that $\pi_{\ast}\kappa^{n-1}\in \overline{\mathcal{B}}(X)$ by the identity 
\[
\overline{Mov}_{1}(X)=\overline{\mathcal{B}}(X),
\]
implied by the transcendental Morse inequality. With the help of Proposition \ref{prop-M<=volhat} and Proposition \ref{prop-key-ineq-to-find-sup}, we can deduce the exact value of $M(\xi,\mu)$. 

\begin{theorem}\label{thm-sup-obtained-proof-mention}
	Under the assumptions above, we have  
	\[
	M(\xi,\mu)=\widehat{vol}(\xi)\in(0,+\infty).
	\]
	In particular, it is independent of the normalized volume form $\mu$.
\end{theorem}

\begin{proof}
	Assume that  
	\[
	[T]_{\text{A}}\cdot\xi=1.
	\]
	Then 
	\[
	\begin{aligned}
		vol([T]_{\text{A}})^{\frac{1}{n}}&:=\inf_{[\Theta]_{\text{BC}}\in \mathcal{B}(X)}{\frac{( [T]_{\text{A}}\cdot [\Theta])  }{\widehat{vol}([\Theta]_{\text{BC}})^{\frac{n-1}{n}}}}\\
		&\leqslant \frac{( [T]_{\text{A}}\cdot \xi) }{\widehat{vol}(\xi)^{\frac{n-1}{n}}}\\
		&=\frac{1}{\widehat{vol}(\xi)^{\frac{n-1}{n}}}.
	\end{aligned}
	\]
	Combined with Proposition \ref{prop-key-ineq-to-find-sup}, we find that there exits a positive $d$-closed $(1,1)$-current $T'\in [T]_{\text{A}}$, such that 
	\[
	\begin{aligned}
		J_{\mu}(T)&\leqslant \inf_{\pi,\kappa}\frac{([T']_{\text{BC}}\cdot \pi_{\ast}\kappa^{n-1})}{vol(\kappa)^{\frac{n-1}{n}}}\\
		&\leqslant \inf_{\pi,\kappa}\frac{(\pi^{\ast}[T']_{\text{BC}}\cdot \kappa^{n-1})}{vol(\kappa)^{\frac{n-1}{n}}}\\
		&\leqslant \inf_{\pi,\kappa}\frac{(\pi^{\ast}[T']_{\text{BC}}\cdot \kappa^{n-1})}{vol(\kappa)^{\frac{n-1}{n}}}\\
		&=vol([T']_{\text{BC}})^{\frac{1}{n}}\\
		&=vol([T]_{\text{A}})^{\frac{1}{n}}\\
		&\leqslant \frac{1}{\widehat{vol}(\xi)^{\frac{n-1}{n}}}
	\end{aligned}
	\]
	as a result of $\partial\overline{\partial}$-lemma on $X$, as well as the transcendental Fujita approximation. Notice that Proposition \ref{prop-M=max-J_mu} moreover implies that 
	\[
	\frac{1}{M(\xi,\mu)}=J_{\mu}(T_{\infty})\leqslant \frac{1}{\widehat{vol}(\xi)}.
	\]
	Combining with Proposition \ref{prop-M<=volhat}, we see that 
	\[
	M(\xi,\mu)=\widehat{vol}(\xi).
	\]
	And the proof is complete. 
\end{proof}

Now we present the proof of Proposition \ref{prop-key-ineq-to-find-sup}.

\begin{proof}[Proof of Proposition \ref{prop-key-ineq-to-find-sup}]
	Fix a normalized smooth volume form $\nu$ on $Y$. And we assume that $\kappa\in\mathcal{K}(Y)$. Then there exists a K\"ahler metric $\omega_{\varepsilon}\in\kappa$, such that 
	\[
	\omega^{n}_{\varepsilon}=\frac{vol(\kappa)}{1+\varepsilon}(\pi^{\ast}\mu+\varepsilon\nu), \quad \text{for any $\varepsilon>0$}
	\]
	according to Yau's solution of the complex Monge-Amp\`ere equations on compact K\"ahler manifolds. Denote by $Z$ the center of $\pi$, i.e., the image of the exceptional divisor under $\pi$. Then on $X\setminus Z$, the form
	\[
	\Theta_{\varepsilon}=\big(\frac{1+\varepsilon}{vol(\kappa)}\big)^{\frac{n-1}{n}}(\pi^{-1})^{\ast}\omega^{n-1}_{\varepsilon}
	\]
	is well-defined and smooth away from $Z$. Moreover, 
	\[
	F_{\mu}(\Theta_{\varepsilon})=\big(\frac{\omega^{n}_{\Theta_{\varepsilon}}}{\mu}\big)^{\frac{n-1}{n}}\geqslant 1,
	\]
	on $X\setminus Z$ by our setting on $\omega_{\varepsilon}$. Now fix a smooth positive $(n-1,n-1)$-form $\Theta_{0}$, such that 
	\[
	F_{\mu}(\Theta_{0})\geqslant 1.
	\]
	Choose a smooth cut-off function $\chi_{\delta}$ in the following sense, 
	\[
	\left\{
	\begin{aligned}
		&\text{Im \,}\chi_{\delta}=[0,1],\\
		&\chi_{\delta}|_{U_{\frac{\delta}{2}}}=0,\\
		&\chi_{\delta}|_{X\setminus U_{\delta}}=1, 
	\end{aligned}
	\right.
	\]
	where $U_{\delta}$ and $U_{\frac{\delta}{2}}$ are $\delta$-neighborhood and $\frac{\delta}{2}$-neighborhood of $Z$, respectively. By the $\delta_{0}$-neighborhood of $Z$, we mean
	\[
	U_{\delta_{0}}=\{x\in X\mid dist_{\omega_{\Theta_{org}}}(x,Z)\leqslant \delta_{0}\}.
	\]
	Now we notice that the $(n-1,n-1)$-form  
	\[
	\Theta_{\varepsilon,\delta}=\chi_{\delta}\Theta_{\varepsilon}+(1-\chi_{\delta})\Theta_{0}
	\]
	is a well-defined smooth positive form, such that 
	\[
	F_{\mu}(\Theta_{\varepsilon,\delta})\geqslant \chi_{\delta}F_{\mu}(\Theta_{\varepsilon})+(1-\chi_{\delta})F_{\mu}(\Theta_{0})\geqslant 1,
	\]
	as a result of the homogeneity and concavity of $F_{\mu}$. Now we see that 
	\[
	\begin{aligned}
		J_{\mu}(T)&=\inf_{
			\begin{subarray}{c}
				\text{$\Theta\in P(X)$,}\\
				\omega^{n}_{\Theta}\geqslant 1.
			\end{subarray}
		}{\langle T,\Theta\rangle}\\
		&\leqslant \langle T, \Theta_{\varepsilon,\delta}\rangle.
	\end{aligned}
	\]
	By the lifting theorem of Alessandrini and Bassanelli\cite[Proposition 3.10]{AB93}, there exists a positive $\partial\overline{\partial}$-closed $(1,1)$-current $\widetilde{T}$, such that 
	\[
	[\widetilde{T}]_{\text{A}}=\pi^{\ast}[T]_{\text{A}},\\
	\]
	And we estimate 
	\[
	\begin{aligned}
		J_{\mu}(T)&\leqslant \int_{X}{\chi_{\delta}T\wedge \Theta_{\varepsilon}}+\int_{X}{(1-\chi_{\delta})T\wedge \Theta_{0}}\\
		&=\big(\frac{1+\varepsilon}{vol(\kappa)}\big)^{\frac{n-1}{n}}\int_{Y}{(\chi_{\delta}\circ \pi)\widetilde{T}\wedge \omega^{n-1}_{\varepsilon}}+\int_{U_{\delta}}{(1-\chi_{\delta})T\wedge \Theta_{0}}\\
		&\leqslant \big(\frac{1+\varepsilon}{vol(\kappa)}\big)^{\frac{n-1}{n}}\int_{Y}{\widetilde{T}\wedge \omega^{n-1}_{\varepsilon}}+\int_{U_{\delta}}{T\wedge \Theta_{0}}\\
		&=\big(\frac{1+\varepsilon}{vol(\kappa)}\big)^{\frac{n-1}{n}}([T]_{\text{A}}\cdot \pi_{\ast}\kappa^{n-1})+\int_{U_{\delta}}{T\wedge \Theta_{0}}.
	\end{aligned}
	\]
	The last equality follows from our specific choice of $\widetilde{T}$. The estimate is not satisfying due to the second extra term on the right-hand side. Now we claim that 
	\[
	\lim_{\delta\rightarrow 0}{\int_{U_{\delta}}{T\wedge \Theta_{0}}}=0
	\]
	This is true due to the following observation. For every $x\in Z$, consider the measure of geodesic ball $B(x,\delta)$ with respect to $\delta$ sufficiently small, so that $B(x,\delta)$ is really a smooth ball. Then the measure of $B(x,\delta)$ with respect to $T\wedge \Theta_{0}$ is 
	\[
	m_{T\wedge\Theta_{0}}(B(x,\delta))=O(\delta^{2n-d(x)}),
	\]
	where 
	\[
	d(x)\in [0,2].
	\]
	This restriction of $d(x)$ follows from the basic facts in geometric measure theory. While 
	\[
	m_{T\wedge \Theta_{0}|_{Z}}(B(x,\delta)\cap Z)=O(\delta^{2(n-k)-d'(x)}),
	\]
	where 
	\[
	d'(x)\in [0,2],
	\]
	and $k$ is the complex codimension of $Z$ in $X$ which is at least $2$. We remark that when we discuss the support of a current, our notation always means the real Hausdorff dimension and its corresponding codimension following the convention in geometric measure theory. This positive gap of order $2k+d'(x)-d(x)$ results in the fact that 
	\[
	\lim_{\delta\rightarrow 0}{\int_{U_{\delta}}{T\wedge\Theta_{0}}}=\lim_{\delta\rightarrow 0}{O(\delta^{2k+\inf_{Z}d'-\sup_{Z}d
		})}=0.
	\]
	To see it clearer, the infimum $N_{\delta}$ of numbers of open geodesic balls of radius $\delta$ covering $U_{\delta}$ and $Z$ is estimated by 
	\[
	N_{\delta}=O(\delta^{-2(n-k)+\sup_{Z}d'}),
	\]
	due to the fact that $Z$ is an analytic subset of $X$. Notice that  
	\[
	\int_{U_{\delta}}{T\wedge\Theta_{0}}=m_{T\wedge\Theta_{0}}(U_{\delta})=O(\delta^{2k+\inf_{Z}d'-\sup_{Z}d}).
	\]
	Thus by letting $\delta$ go to $0$, we get rid of the annoying term in the inequality above as 
	\[
	2k+\inf_{Z}d'-\sup_{Z}d>0.
	\] 
	By the arbitrariness of $\varepsilon\in \mathbb{R}_{>0}$, we obtain that 
	\[
	J_{\mu}(T)\leqslant \frac{([T]_{\text{A}}\cdot \pi_{\ast}\kappa^{n-1})}{vol(\kappa)^{\frac{n-1}{n}}}.
	\]
	Now by the arbitrariness of $\kappa\in \mathcal{K}(Y)$, as well as the continuity of the intersection pairing, we see that 
	\[
	J_{\mu}(T)\leqslant \frac{([T]_{\text{A}}\cdot \pi_{\ast}\beta^{n-1})}{vol(\beta)^{\frac{n-1}{n}}},
	\]
	for every nef $(1,1)$-class $\kappa$ on $Y$ whose volume is positive. This exactly allows $\kappa$ to be an arbitrary nef and big $(1,1)$-class. The proof is thus complete. 
\end{proof}

We finally remark that by Theorem \ref{thm-sup-vol}, we find all the intermediate inequalities become equal. Moreover, if $T_{\infty}$ is $d$-closed. The successive identities above force that 
\[
\int_{X}{\langle T^{n}_{\infty}} \rangle =vol([T_{\infty}]_{\text{A}})=vol([T_{\infty}]_{\text{BC}}),
\]
i.e., $T_{\infty}$ is a positive $d$-closed $(1,1)$-current of full mass. In particular, we find that 
\[
\langle T^{n}_{\infty}\rangle=vol([T_{\infty}]_{\text{BC}})\mu
\]
by the continuity of the pairing. And it must be of minimal singularity thanks to the theory of degenerate complex Monge-Amp\`ere equations developed by Boucksom, Eyssidieux, Guedj and Zeriahi in \cite{BEGZ10}, as well as our assumption that $\mu$ is a smooth normalized volume form on the compact manifold $X$. If $T_{\infty}$ is not $d$-closed, we cannot say too much about it. This is because of the lack of general theory of pluri-potential analysis with potential forms to our knowledge.

\section{Corollaries}\label{sec-corollaries}

By the results above, we immediately obtain the following corollary.

\begin{corollary}\label{cor-vol-equivalent-Kahler}
	Under the setting above, we assume that $X$ is a compact K\"ahler manifold, such that 
	\[
	n=\dim_{\mathbb{C}}X\geqslant 3.
	\]
	Then for every $\xi\in \mathcal{B}(X)$, 
	\[
	\widehat{vol}(\xi)=\sup_{\Theta\in\mathcal{P}(\xi)}{\int_{X}{\omega^{n}_{\Theta}}}.
	\]
	This generalizes the equivalence of the  analytic volume and cohomological volume of every big $(1,1)$-class to the case of every balanced class on an arbitrary compact K\"ahler manifold( of dimension at least $2$, the $2$-dimensional case reduces to the case of K\"ahler classes). And $\widehat{vol}(\xi)$ is the supremum of twisted constants of the form-type Calabi-Yau equation with respect to an arbitrary smooth normalized volume form $\mu$. The supremum of twisted constants can be smoothly attained if and only if $\xi=\kappa^{n-1}$ for some K\"ahler class $\kappa$ on $X$. 
\end{corollary}

Notice that we claim that $M(\xi,\mu)$ cannot be smoothly attained when $\xi\notin\mathbf{b}(\mathcal{K}(X))$. However, we conjecture that it can be attained by a non-smooth $\varphi$ in certain non-pluripolar product sense when $\varphi$ is not too singular. Now we will give the evidence of such claim. Fix a K\"ahler metric $\omega_{0}$ on the $n$-dimensional $X$, for every $\varphi\in C^{\infty}(X,\Lambda^{n-2,n-2}_{\mathbb{R}})$, we see that 
\[
\int_{X}{\sqrt{-1}\partial\overline{\partial}\varphi\wedge \omega_{0}}=0
\]
by Stokes' theorem. Then it is clear that 
\[
\int_{X}{\Theta\wedge \omega_{0}}=\int_{X}{\Theta_{org}\wedge\omega_{0}}
\]
for every $\Theta\in \mathcal{S}(\xi,\mu)$ for a fixed $\mu$. By the mass compactness theorem for positive currents in \cite[Proposition 1.23, Chapter 3]{Dem12} again, we can find a weakly convergent sequence $\{\Theta_{i}\}_{i\in\mathbb{N}}(\subset \mathcal{S}(\xi,\mu))$ of smooth $d$-closed positive $(n-1,n-1)$-forms, such that 
\[
\lim_{i\rightarrow +\infty}C(\Theta_{i})=\widehat{vol}(\xi).
\] 
And the weak limit of $\{\Theta_{i}\}_{i\in\mathbb{N}}$, a positive $(n-1,n-1)$-current $\Theta_{\infty}$, is also $d$-closed.

Notice that balancedness is preserved by birational mappings according to the paper \cite{AB93} of Alessandrini and Bassanelli. Thus we obtain the following corollary according to our proof of Theorem \ref{thm-sup-vol}. 

\begin{corollary}\label{cor-vol-equivalent-Fujiki-class-mentioned}
	Under the setting above, we assume that $X$ is a compact complex manifold in the Fujiki class $\mathcal{C}$, such that 
	\[
	n=\dim_{\mathbb{C}}X\geqslant 3.
	\]
	Then for every $\xi\in\mathcal{B}(X)$, 
	\[
	\sup_{\Theta\in\mathcal{P}(\xi)}{\int_{X}{\omega^{n}_{\Theta}}}=\inf_{\beta\in Big^{1,1}(X)}{\big(\frac{(\xi\cdot \beta)}{vol(\beta)^{\frac{1}{n}}}\big)^{\frac{n}{n-1}}}=\widehat{vol}(\xi).
	\]
	Here the second equality is due to the Fujiki assumption and the transitivity of the validity of the duality 
	\[
	\mathcal{B}(X)^{\vee}=\mathcal{E}^{1,1}(X)
	\] 
	down the modifications with smooth K\"ahler dominants.
\end{corollary}

\begin{proof}
	By definition, it is clear that 
	\[
	\mathcal{E}^{1,1}(X)\subseteq \mathcal{B}(X)^{\vee}.
	\]
	We prove the other direction by contradiction. Assume that 
	\[
	\mathcal{B}(X)^{\vee}\setminus\mathcal{E}^{1,1}(X)\ne \emptyset.
	\]
	Then there exists a nonzero 
	\[
	\beta'\in\mathcal{B}^{\vee}\setminus\mathcal{E}^{1,1}(X).
	\]
	As $X$ is in the Fujiki class $\mathcal{C}$, there is a modification 
	\[
	\pi:Y\rightarrow X,
	\]
	such that $Y$ is a compact K\"ahler manifold. As 
	\[
	\pi_{\ast}\pi^{\ast}=\text{Id}_{H^{1,1}_{\text{BC}}(X,\mathbb{R})},
	\]
	we see that $\pi^{\ast}\beta'$ is a non-zero $(1,1)$-class which is not pseudo-effective. By the duality 
	\[
	\mathcal{B}(Y)^{\vee}=\mathcal{E}^{1,1}(Y)
	\]
	on $Y$, there is a $\gamma=\overline{\pi}_{\ast}(\kappa^{n-1})\in\mathcal{B}(Y)$, such that 
	\[
	(\pi^{\ast}\beta'\cdot\gamma)<0.
	\]
	for some modification $\overline{\pi}:\widetilde{Y}\rightarrow Y$ from a K\"ahler manifold $\widetilde{Y}$, and a $\kappa\in\mathcal{K}(\widetilde{Y})$. Then we see  
	\begin{equation}\label{eq-inequality-to-BDPP-dual-in-Fujiki}
		\begin{aligned}
			(\beta'\cdot(\pi\circ\overline{\pi})_{\ast}(\kappa^{n-1}))&=(\beta'\cdot\pi_{\ast}\overline{\pi}_{\ast}(\kappa^{n-1}))\\
			&=(\pi^{\ast}\beta'\cdot\overline{\pi}_{\ast}(\kappa^{n-1}))\\
			&=(\pi^{\ast}\beta'\cdot\gamma)\\
			&<0.
		\end{aligned}
	\end{equation}
	It is clear by a similar argument to that in \cite{BDPP13}, we see that   
	\[
	(\pi\circ\overline{\pi})_{\ast}(\kappa^{n-1})\in \overline{\mathcal{B}}(X).
	\]
	Then the inequality (\ref{eq-inequality-to-BDPP-dual-in-Fujiki}) contradicts the fact that 
	\[
	\beta'\in\mathcal{B}(X)^{\vee}.
	\]
	Thus 
	\[
	\mathcal{B}(X)^{\vee}\setminus\mathcal{E}^{1,1}(X)=\emptyset.
	\]
	Hence we obtain that 
	\[
	\mathcal{B}(X)^{\vee}=\mathcal{E}^{1,1}(X).
	\]
	Then the inequality 
	\begin{equation}\label{eq-inequality-analytic-vol-<hat-vol-Fujiki}
		\sup_{\Theta\in\mathcal{P}(\xi)}{\int_{X}{\omega^{n}_{\Theta}}}\leqslant \widehat{vol}(\xi)
	\end{equation}
	can be obtained in a similar fashion to the proof of Proposition \ref{prop-M<=volhat}. The validity of the $\partial\overline{\partial}$-lemma on $X$( in Fujiki class $\mathcal{C}$) and the duality above imply the following fact. On the other hand, we notice that
	\begin{equation}\label{eq-contain-to-obtain-inequality-of-vols}
		\iota (\mathcal{E}^{1,1}_{\partial\overline{\partial}}(X))\subseteq \mathcal{B}(X)^{\vee}
	\end{equation} 
	by definition. We can similarly prove by contradiction that 
	\[
	\iota(\mathcal{E}^{1,1}_{\partial\overline{\partial}}(X))=\mathcal{B}(X)^{\vee}
	\]
	with the help of the results of Alessandrini and Bassanelli in \cite{AB93}. This makes the estimate of $vol([T]_{\text{A}})$ applicable in the case of Fujiki manifolds. Then a similar proof of Proposition \ref{prop-key-ineq-to-find-sup} and the proof of Theorem \ref{thm-sup-obtained-proof-mention} suffice to obtain that 
	\[
	\sup_{\Theta\in\mathcal{P}(\xi)}{\int_{X}{\omega^{n}_{\Theta}}}\geqslant  \frac{1}{vol([T'_{\infty}]_{\text{A}})}\geqslant \widehat{vol}(\xi).
	\]
	Here $[T'_{\infty}]_{\text{A}}$ is a pseudo-effective class such that 
	\[
	([T'_{\infty}]_{\text{A}}\cdot\xi)=1.
	\]
	Combined with the inequality (\ref{eq-inequality-analytic-vol-<hat-vol-Fujiki}), the proof is complete. 
\end{proof}

We mention that the validity of $\partial\overline{\partial}$-lemma for every Fujiki manifold is important to Corollary \ref{cor-vol-equivalent-Fujiki-class-mentioned}. And similar arguments to those below Corollary \ref{cor-vol-equivalent-Kahler} also apply to this case as a result of the fact that a compact complex manifold in the Fujiki class $\mathcal{C}$ always admits a smooth K\"ahler dominant with respect to a modification, which makes it plausible to find the limit current in the K\"ahler dominant and take its direct image with respect to the modification above.

Surprisingly, as a by product in the proof of Corollary \ref{cor-vol-equivalent-Fujiki-class-mentioned}, we obtain a generalization to theorem by Chiose, R\u{a}sdeaconu and \c{S}uvaina in their paper \cite[Theorem 1.4]{CRS22} to the case of Fujiki class $\mathcal{C}$ . 

\begin{corollary}\label{cor-FX-duality-to-Fujiki-mentioned}
	If $X$ is a compact complex manifold in the Fujiki class $\mathcal{C}$ such that 
	\[
	n=\dim_{\mathbb{C}}X\geqslant 3.
	\]
	Then 
	\[
	\mathcal{B}(X)^{\vee}=\iota(\mathcal{E}^{1,1}_{\partial\overline{\partial}}(X)).
	\]
\end{corollary} 

There exists compact balanced manifold $X$ on which the duality on fails. We refer the reader to the paper \cite[Theorem 1.3]{CRS22} of Chiose, R\u{a}sdeaconu and \c{S}uvaina. The conjecture raised by Popovici in his paper \cite[Conjecture 6.1]{Popv17}, which predicts the validity of the duality on every compact balanced manifold which satisfies the $\partial\overline{\partial}$-lemma, is however, still open.

\section{Acknowledgement}

This is a rough draft of our recent works. Thus it contains typos. Therefore, we leave the formal acknowledgement in the next version. We post it here as a piece of evidence for mid-term assessment of our recent study.

\end{document}